\documentclass[11pt,a4paper]{amsart}
\usepackage{amsmath,amssymb,mathtools,array,booktabs,geometry,enumitem}
\usepackage{hyperref}
\hypersetup{
  colorlinks=true,
  linkcolor=red,
  citecolor=green,
  urlcolor=blue
}
\allowdisplaybreaks[2]
\numberwithin{equation}{section}
\theoremstyle{plain}
\newtheorem{theorem}{Theorem}[section]
\newtheorem{proposition}[theorem]{Proposition}
\newtheorem{lemma}[theorem]{Lemma}
\newtheorem{corollary}[theorem]{Corollary}
\newtheorem*{thmA}{Theorem A}
\newtheorem*{thmB}{Theorem B}
\newtheorem*{thmC}{Theorem C}
\newtheorem*{thmD}{Theorem D}
\theoremstyle{remark}
\newtheorem{remark}[theorem]{Remark}
\DeclareMathOperator{\rank}{rank}\DeclareMathOperator{\Ann}{Ann}\DeclareMathOperator{\End}{End}\DeclareMathOperator{\im}{im}\DeclareMathOperator{\lcm}{lcm}\DeclareMathOperator{\Proj}{Proj}\DeclareMathOperator{\Res}{Res}
\newcommand{\F}{\mathbb F}\newcommand{\N}{\mathbb N}\newcommand{\m}{\mathfrak m}\newcommand{\eHK}{\mathrm e_{\mathrm{HK}}}\newcommand{\cO}{\mathcal O}\newcommand{\cF}{\mathcal F}\newcommand{\sh}[1]{\langle#1\rangle}

\title[Ascending chains of \(F\)-signatures]{Ascending chains of \(F\)-signatures and the Brenner--Monsky quartics}
\author{Hoang Le Truong}
\address{Institute for Artificial Intelligence, University of Engineering and Technology, Vietnam National University, Hanoi, 144 Xuan Thuy Street, Hanoi, Vietnam}
\email{hltruong@vnu.edu.vn}
\email{truonghoangle@gmail.com}
\author{Hoang Ngoc Yen}
\address{Faculty of Mathematics, Thai Nguyen University of Education, 20 Luong Ngoc Quyen Street, Thai Nguyen, Vietnam}
\email{yenhn@tnue.edu.vn}
\thanks{The authors are grateful to Tran Nam Trung for his contributions to an earlier version of this work.}
\thanks{ChatGPT (OpenAI) was used in an iterative drafting process based on the authors' research notes and detailed instructions, and to assist with subsequent revisions of the manuscript. The authors take responsibility for the final manuscript.}
\begin{document}
\begin{abstract}
We establish the formulas predicted by Adams, Sandstrom and Simpson for the \(F\)-signatures of suspensions of the Brenner--Monsky quartics and their sums in disjoint sets of variables. Instead of determining the individual Jordan multiplicities in the Frobenius quotients, we compute the total multiplicity of the odd Jordan blocks by a homological recurrence. The normalized splitting numbers are nondecreasing, and the signatures strictly increasing, in each coefficient degree. For a fixed number \(t\) of quartics with finite coefficient degrees at least two, the signature determines the multiset of degrees, and the spectrum has order type \(\omega^t\). We determine the successive derived sets, including the contributions from coefficients of degree one. In every prime characteristic the ascending chain condition for \(F\)-signatures of complete strongly \(F\)-regular local algebras with algebraically closed residue field holds precisely in dimensions at most two. The dimension threshold is obtained independently of the quartic computations, using suspensions of squarefree binary forms.
\end{abstract}
\maketitle
\section{Introduction}
Let $(R,\mathfrak m,k)$ be an $F$-finite Noetherian local ring of characteristic $p>0$ and dimension $d$, with perfect residue field. Recall that $F$-finiteness means that the Frobenius endomorphism is finite. For $q=p^e$, write $I^{[q]}$ for the ideal generated by the $q$th powers of the elements of an ideal $I$ of $R$, and let $F_*^eR$ denote $R$ with scalar multiplication $r\cdot x=r^q x$. Let $a_q(R)$ be the maximal rank of a free direct summand of $F_*^eR$. The limits
\[
 e_{\mathrm{HK}}(R)=\lim_{q\to\infty}\frac{\ell_R(R/\mathfrak m^{[q]})}{q^d},
 \qquad s(R)=\lim_{q\to\infty}\frac{a_q(R)}{q^d}
\]
are the Hilbert--Kunz multiplicity and the $F$-signature of $R$, respectively. Here $\ell_R(-)$ denotes length, and limits in $q$ are taken along powers of $p$. The Hilbert--Kunz function originates in the work of Kunz \cite{Kunz,Kunz76}. The study of Frobenius decompositions by Smith and Van den Bergh \cite{SVdB} led to the definition of the $F$-signature by Huneke and Leuschke \cite{HL}. The existence of the two limits was established by Monsky \cite[Theorem 1.8]{Monsky83} and Tucker \cite[Theorem 4.9]{Tucker}, respectively. The Hilbert--Kunz multiplicity and the $F$-signature are important numerical invariants of singularities in positive characteristic. For their basic properties and further developments, we refer the reader to \cite{AL,HL,Tucker,HunekeSurvey,BSTspl,BST} and the references therein. For asymptotic results relating Hilbert--Kunz multiplicities of ordinary powers to normalized Hilbert coefficients of Frobenius powers, see \cite{TT26coeff}.

A subset of $\mathbb R$ satisfies the ascending chain condition (ACC) if every nondecreasing sequence in it is eventually constant. The study of chain conditions for numerical invariants of singularities is motivated in part by Shokurov's conjecture \cite{Sho92} on log canonical thresholds. Hacon, McKernan and Xu \cite{HMX14} proved that these thresholds satisfy ACC in fixed dimension when the coefficients are taken from prescribed sets satisfying the descending chain condition (DCC). In positive characteristic, Sato \cite{Sat21} established ACC for $F$-pure thresholds in fixed characteristic and embedding dimension.

For Hilbert--Kunz multiplicities, the corresponding question is whether DCC holds. Using Monsky's computation for a family of plane quartics \cite{Monsky98}, Polstra and Smirnov \cite[Example 4.9]{PS} observed that this is not the case, even for hypersurfaces in a fixed regular local ring. They also suggested (in the discussion following Example 4.9) that the $F$-signatures of a similar family of hypersurfaces should form an infinite strictly increasing sequence. Adams, Sandstrom and Simpson \cite{ASS} subsequently showed that such a sequence would arise from a family of four-dimensional hypersurfaces in characteristic two if their conjecture on the Brenner--Monsky quartics were true.

In this paper we establish the formulas for $F$-signatures predicted by Adams, Sandstrom and Simpson without assuming their conjecture. We also describe the order and accumulation structure of the spectra arising from sums of these quartics. More generally, for every prime characteristic we show that the set of $F$-signatures of $d$-dimensional complete strongly $F$-regular local $k$-algebras with residue field $k$, where $k$ is algebraically closed, satisfies ACC if and only if $d\le2$.

We call a hypersurface with equation $uv+g=0$, where $g$ is independent of $u,v$, a suspension of $g$. The Frobenius invariants of suspensions are governed by multiplication by $g$ on the Frobenius truncations of a polynomial ring. The study of such multiplication maps is closely related to Monsky's work on Hilbert--Kunz series \cite{Monsky08,Monsky09} and to the theory of $p$-fractals developed by Monsky and Teixeira \cite{MT,MT06}; see also \cite{CZ25} for weak $p$-fractals and \cite{CSTZ24} for signature functions of diagonal hypersurfaces. For related computations of Hilbert--Kunz and Frobenius splitting series of suspensions of a nodal cubic and sums of such cubics, see Truong \cite{Tru26}. Our use of a continuous colength profile is also related in spirit to the density-function approach to filtrations of graded ideals developed by Das and Truong \cite{DT26}, although the profile here arises from powers of a nilpotent multiplication operator on Frobenius truncations.

Let $K$ be a perfect field of characteristic two. For $0\ne a\in K$, put
\[
 g_a=z^4+xyz^2+(x^3+y^3)z+ax^2y^2,\qquad
 X_a=K[[x,y,z,u,v]]/(uv+g_a),
\]
and set $m=[\mathbb F_2(a):\mathbb F_2]$ if $a$ is algebraic, and $m=\infty$ otherwise. Monsky studied the Hilbert--Kunz functions of the point-$S_4$ quartics in \cite{Monsky98}. This family is also central to the counterexample to localization of tight closure constructed by Brenner and Monsky \cite{BM}. Related quartic multiplication pencils occur in the work of Trung and Truong \cite{TT26reg} on superlinear regularity of Frobenius powers and in the study of growth and nonconvergence of generalized Hilbert--Kunz functions by Truong and Yen \cite{TY26ghk}. Adams, Sandstrom and Simpson obtained a conditional formula for $s(X_a)$ in \cite[Theorem 2.19]{ASS}. Our first result establishes the predicted formula unconditionally, including the case of coefficient degree one.

\begin{thmA} With the notation above, one has
\[
 s(X_a)=\begin{cases}
 185/476,&m=1,\\[2pt]
 \dfrac{11}{28}-\dfrac{1}{4(2^{3m}-1)},&2\le m<\infty,\\[2pt]
 11/28,&m=\infty,
 \end{cases}
 \qquad e_{\mathrm{HK}}(X_a)=2-s(X_a).
\]
The signatures for algebraic coefficients increase strictly with $m$ and converge to $11/28$.
\end{thmA}

The conjecture of Adams, Sandstrom and Simpson \cite[Conjecture 2.2]{ASS} concerns the individual odd Jordan multiplicities of multiplication by $g_a$ on
\[
 K[x,y,z]/(x^q,y^q,z^q).
\]
For the purpose of computing $s(X_a)$, however, it is enough to determine the total multiplicity of the odd Jordan blocks. The main point of our proof is that this total can be computed without determining the individual multiplicities. We study the homology of two finite-length graded modules under extension of scalars along coordinate squaring, and obtain a recursion for the total odd multiplicity. The resulting formula establishes the predicted numerical values without determining the individual odd Jordan multiplicities in their conjecture.

The same approach applies to sums of quartics in disjoint sets of variables, for which Adams, Sandstrom and Simpson obtained a conditional formula in \cite[Theorem 3.2]{ASS}. Let $t\ge1$ and $\mathbf a=(a_1,\ldots,a_t)$, with all $a_i\in K\setminus\{0\}$. Set
\[
 X_{\mathbf a}=K[[u,v,x_i,y_i,z_i\mid1\le i\le t]]\bigg/\left(uv+\sum_{i=1}^t g_{a_i}(x_i,y_i,z_i)\right).
\]
Write $m_i=[\mathbb F_2(a_i):\mathbb F_2]$ for algebraic $a_i$, and $m_i=\infty$ otherwise, and write $\mathbf m=(m_1,\ldots,m_t)$. For $n\ge1$ put
\begin{equation}\label{eq:c}
 c_m(n)=\begin{cases}
 \dfrac23+\dfrac43(-1/2)^n,&m=1,\\
 \mathbf 1_{m\mid n},&2\le m<\infty,\\
 0,&m=\infty,
 \end{cases}
\end{equation}
where $\mathbf 1_{m\mid n}$ is one if $m\mid n$, and zero otherwise.
\begin{thmB} With the notation above, the following statements hold.
\begin{enumerate}[label=(\roman*),leftmargin=*,itemsep=1pt]
\item For $e\ge1$,
\[
 \frac{a_{2^e}(X_{\mathbf a})}{2^{e(3t+1)}}=\frac12-\frac1{2^{t+1}}\sum_{n=1}^{e-1}\frac{\prod_{i=1}^t(3+c_{m_i}(n))}{2^{(2t+1)n}}.
\]
\item The normalized splitting numbers are nondecreasing in each $m_i$, and their limit, denoted by $S_t(\mathbf m)=s(X_{\mathbf a})$, is rational and strictly increasing in each $m_i$.
\item On the set of nondecreasing tuples with entries in $\{2,3,\ldots\}\cup\{\infty\}$, the map $S_t$ is strictly order-preserving for the lexicographic order. In particular, for fixed $t$, the signature determines the multiset of degrees on this domain.
\end{enumerate}
\end{thmB}

The series in Theorem B also determines the order type and the successive derived sets of the signature spectrum.

For a subset $E\subseteq\mathbb R$, let $E'$ be its set of accumulation points in $\mathbb R$, and define $E^{(0)}=E$ and $E^{(j+1)}=(E^{(j)})'$. In forming spectra we may extend the coefficient field to realize all degrees. Put $\mathcal Q_t=\{S_t(\mathbf m):\mathbf m\in\mathbb N_{>0}^t\}$.
\begin{thmC} With the notation above, the following statements hold.
\begin{enumerate}[label=(\roman*),leftmargin=*,itemsep=1pt]
\item For $1\le j\le t$,
\[
 \mathcal Q_t^{(j)}=\{S_t(\mathbf m):\mathbf m\in(\mathbb N_{>0}\cup\{\infty\})^t,\ \#\{i:m_i=\infty\}\ge j\}.
\]
In particular,
\[
 \mathcal Q_t^{(t)}=\left\{\frac12-\frac{3^t}{2^{t+1}(2^{2t+1}-1)}\right\},\qquad \mathcal Q_t^{(t+1)}=\varnothing.
\]
\item The spectrum restricted to finite degrees at least two has order type $\omega^t$.
\end{enumerate}
\end{thmC}

We next determine the precise dimension threshold for ACC in arbitrary positive characteristic. The argument is independent of the quartic computations: suspensions of binary forms yield strictly increasing sequences in dimension three, whereas the classification of strongly $F$-regular surface singularities gives ACC in dimension two. For Hilbert--Kunz computations involving the cross-ratio of a binary quartic, see \cite{Mon05}; see also \cite{MT,Teixeira} for syzygy-gap methods.

\begin{thmD} Let $k$ be an algebraically closed field of characteristic $p>0$. Then the following statements hold.
\begin{enumerate}[label=(\roman*),leftmargin=*,itemsep=1pt]
\item The set of $F$-signatures of $d$-dimensional complete strongly $F$-regular Noetherian local $k$-algebras with residue field $k$ satisfies the ascending chain condition if and only if $d\le2$.
\item For every $r\ge2$, the signatures of the rings $k[[x,y,u,v]]/(uv+f)$, with $f$ a squarefree binary form of degree $2r$ over $\overline{\mathbb F}_p\subseteq k$, have supremum $2/(3r)$, which is not attained. There is a strictly increasing sequence tending to this supremum. These rings are strongly $F$-regular isolated hypersurface singularities of multiplicity two.
\end{enumerate}
\end{thmD}

The construction in Theorem D uses splitting types of rank-two bundles on the projective line and a uniform estimate for the splitting numbers. In dimensions at least three, the strictly increasing sequences already occur among hypersurfaces of multiplicity two. We also prove ACC for suspensions of binary forms with at most three distinct projective roots and show that the monotonicity in Theorem B does not extend to the family of binary quartics with four distinct roots. The splitting-rank formula used below is a Fedder-type formula \cite{Fed83,BSTspl}.

Section 2 establishes the suspension formulas and uniform estimates. Sections 3 and 4 compute the odd Jordan multiplicities. Theorems A--C are proved in Section 5 and Theorem D in Section 6.

\section{Frobenius invariants of hypersurface suspensions}
We express the splitting numbers of suspensions in terms of colength functions and obtain estimates for their limits and specializations.
Let \(K\) be a perfect field of characteristic \(p>0\), and let \(g\) be a nonzero polynomial of total degree \(r>0\), with zero constant term, in \(N\) variables. Put
\[
 B_q=K[x_1,\ldots,x_N]/(x_1^q,\ldots,x_N^q),\qquad
 Y_g=K[[x_1,\ldots,x_N,u,v]]/(uv+g).
\]
Thus \(\dim Y_g=N+1\). Let \(b_{q,l}\) be the number of length-\(l\) Jordan blocks of multiplication by \(g\) on \(B_q\). Since \(g^q=0\) in \(B_q\), the colengths
\[
 E_q(j)=\dim_K B_q/(g^j)=\sum_{l=1}^q b_{q,l}\min(l,j),\quad 0\le j\le q,
\]
determine the Jordan type. For related colength functions and their connection with the \(F\)-signature of a pair, see \cite{MT,BST}. Write \(H_q\) for the piecewise linear interpolant of the values \(E_q(j)/q^N\) at \(j/q\), and \(\sigma_q=a_q(Y_g)/q^{N+1}\).
The following proposition relates the splitting numbers to the second moment of the Jordan block lengths.
\begin{proposition}\label{prop:profile} With the notation above, the following statements hold.
\begin{enumerate}
\item[i)] The values of the functions \(H_q\) at their common mesh points agree and determine a continuous, nondecreasing, concave function \(H_g:[0,1]\to[0,1]\). Its right derivative at zero is
\[
 c_g=\eHK(K[[x_1,\ldots,x_N]]/(g))\le r.
\]
The principal-pair signature satisfies \(s(K[[x_1,\ldots,x_N]],g^t)=1-H_g(t)\) for \(0\le t\le1\). Here the principal-pair signature is the limit of \(q^{-N}\rank(g^{\lceil t(q-1)\rceil}\mid B_q)\).
\item[ii)] The splitting numbers and the signature satisfy
\begin{gather}
 a_q(Y_g)=\sum_l l^2 b_{q,l},\qquad
 \sigma_q=2-2\int_0^1 H_q(t)\,dt,\label{eq:moment}\\
 s(Y_g)=2-2\int_0^1 H_g(t)\,dt=2-\eHK(Y_g).\label{eq:integral}
\end{gather}
\item[iii)] One has
\begin{equation}
 s(Y_g)\ge\frac1{c_g},\qquad 0\le H_g-H_q\le\frac{c_g}{4q},\qquad
 0\le\sigma_q-s(Y_g)\le\frac{c_g}{4q^2}.\label{eq:error}
\end{equation}
The constant \(1/4\) in the final estimate is sharp in odd characteristic.
\end{enumerate}
\end{proposition}
\begin{proof}
\textup{i)} Write \(g^{(p)}\) for the polynomial obtained from \(g\) by raising its coefficients to their \(p\)th powers. Decompose \(B_{pq}\) into the \(p^N\) subspaces spanned by monomials whose exponents have prescribed residue classes modulo \(p\). Under the natural identification of each subspace with \(B_q\), multiplication by \(g^{pj}\) corresponds to multiplication by \((g^{(p)})^j\). The matrices of multiplication by \(g^j\) and \((g^{(p)})^j\) on \(B_q\) are related by the Frobenius automorphism of \(K\) and hence have the same rank. It follows that \(E_{pq}(pj)=p^NE_q(j)\). The successive differences of \(E_q\) are the numbers of blocks of length at least \(j\), so the interpolants are concave. A leading monomial \(x^\gamma\) of \(g\) gives \(E_q(1)\le\sum_i\gamma_iq^{N-1}\le rq^{N-1}\). Since the slopes of the interpolants are nonnegative and nonincreasing, this bounds all their slopes. The compatible interpolants are therefore uniformly \(r\)-Lipschitz and converge uniformly to \(H_g\). By the definition of Hilbert--Kunz multiplicity, the initial secant slopes \(E_q(1)/q^{N-1}\) converge to \(c_g\). Since \(H_g(0)=0\) and \(H_g\) is concave, \(H_g'(0+)=c_g\) and its one-sided slopes lie in \([0,c_g]\). 

At the mesh points the principal-pair formula \cite[Proposition 4.1]{BST} gives
\[
 s(K[[x_1,\ldots,x_N]],g^{j/q})=q^{-N}\rank(g^j\mid B_q)=1-H_g(j/q).
\]
Continuity of the principal-pair signature \cite[Section 3]{BST} extends the identity. The derivative at zero also follows from \cite[Theorem 4.4]{BST}.

\textup{ii)} By the Fedder-type formula for splitting numbers \cite[Corollary 4.14]{BSTspl}, \(a_q(Y_g)\) is the rank of \((uv+g)^{q-1}\) on \(B_q[u,v]/(u^q,v^q)\). As a \(K[z]\)-module, with \(z\) acting as multiplication by \(g\), each Jordan block of length \(l\) is isomorphic to \(K[z]/(z^l)\). Tensoring with \(K[u,v]/(u^q,v^q)\), we may thus compute its contribution on \(K[z,u,v]/(z^l,u^q,v^q)\). Write \(w=(uv+z)^{q-1}\). Since \(zw=-uvw\) and \((uv)^{q-l}\) divides \(w\), the image is spanned by \(u^iv^jw\), \(0\le i,j<l\). Their \(z^{l-1}\)-coefficients are distinct nonzero monomials, as \(\binom{q-1}{i}=(-1)^i\) in \(K\). Hence the rank is \(l^2\). Its contribution to the Hilbert--Kunz colength is the dimension of the cokernel of multiplication by \(uv+z\). Eliminating \(z\), we obtain
\[
 \dim_K K[u,v]/(u^q,v^q,(uv)^l)
 =q^2-(q-l)^2=2ql-l^2.
\]
This is also equal to \(l+2\sum_{j=1}^{q-1}\min(l,j)\). Summing over the blocks gives \eqref{eq:moment} by the trapezoidal rule. In particular, the Hilbert--Kunz colength is \(2q^{N+1}-a_q(Y_g)\). Passing to the limit, using the uniform convergence in (i), gives \eqref{eq:integral} (cf. \cite[Theorem 2.2]{Monsky08}, \cite[Lemma 2.4(1)]{ASS}, \cite[proof of Theorem 11(2) and Proposition 15]{HL}).

\textup{iii)} Since \(H_g(0)=0\) and \(H_g(1)=1\), concavity gives \(c_g\ge1\) and \(H_g(t)\le\min(c_gt,1)\). Integrating this bound in \eqref{eq:integral} yields \(s(Y_g)\ge1/c_g\). On a mesh interval \([u,v]\) the difference from the chord at \(t\) is
\[
 \frac{(t-u)(v-t)}{v-u}\left(\frac{H_g(t)-H_g(u)}{t-u}-\frac{H_g(v)-H_g(t)}{v-t}\right).
\]
This is between zero and \(c_g/(4q)\). Let \(\mu=-D^2H_g\) be the positive measure on \((0,1)\) defined by the distributional second derivative of the concave function. Atoms at mesh points contribute no interpolation error. For a unit slope decrease at \(z\in(u,v)\), the interpolation error is a tent of height \((z-u)(v-z)/(v-u)\). Integrating these tents against \(\mu\), we find that the area above the chord equals \(\frac12\int_{(u,v)}(z-u)(v-z)\,d\mu(z)\). Since the total slope decrease is at most \(c_g\), summing and multiplying by two proves \eqref{eq:error}. For \(g=x_1^2\) and odd \(q\), the profile is \(\min(2t,1)\), and its corner is the midpoint of a mesh interval. Equality holds.
\end{proof}
We next compare the splitting numbers at consecutive Frobenius levels.
\begin{proposition}\label{prop:diff}
Let \(r_p(l)\) be the remainder of \(l\) modulo \(p\), and put
\[
 W_q(g)=\sum_{l=1}^q r_p(l)(p-r_p(l))b_{q,l}.
\]
Then one has
\begin{equation}\label{eq:diff}
 \sigma_q-\sigma_{pq}=\frac{W_{pq}(g)}{(pq)^{N+1}},\qquad
 s(Y_g)=1-\sum_{e\ge1}\frac{W_{p^e}(g)}{p^{e(N+1)}}.
\end{equation}
In characteristic two, \(W_q(g)\) is precisely the number \(O_q(g)\) of odd Jordan blocks.
\end{proposition}
\begin{proof}
Decomposing the monomials in \(B_{pq}\) according to their exponent classes modulo \(p\), we see that multiplication by \(g^p\) has the Jordan type of \(p^N\) copies of multiplication by \(g\) on \(B_q\) (with Frobenius-conjugate coefficients). A block of size \(l=pa+r\), \(0\le r<p\), splits under the \(p\)th power into \(p-r\) blocks of size \(a\) and \(r\) of size \(a+1\), omitting zeros. The identity
\[
 p((p-r)a^2+r(a+1)^2)-(pa+r)^2=r(p-r)
\]
and \eqref{eq:moment} give the first formula. Summing from \(\sigma_1=1\) proves the second.
\end{proof}

Let \(k_0\) be a finite field and \(f_T\in k_0[T][x_1,\ldots,x_N]\) have zero constant term in the variables, total variable degree at most \(D\), and parameter degree at most \(b\ge1\). Work over perfect extension fields containing the generic parameter \(\eta\) and each specialization \(a\) with \(f_a\ne0\). Write \(E_{a,q}(j)\) and \(\sigma_q(a)\) for the colength and normalized splitting number associated with \(f_a\), respectively, and set \(\Delta(a)=s(Y_{f_\eta})-s(Y_{f_a})\).
The following theorem gives quantitative estimates for specialization in a one-parameter family.
\begin{theorem}\label{thm:spec} With the notation above, the following statements hold.
\begin{enumerate}
\item[i)] \(H_{f_a}\ge H_{f_\eta}\), and \(\Delta(a)=0\) if and only if all Frobenius-node colengths agree.
\item[ii)] If \(E_{a,q}(j)-E_{\eta,q}(j)=c>0\), then \(\Delta(a)\ge 2c^2/(Dq^{2N})\). The same bound holds for the difference \(\sigma_{p^h q}(\eta)-\sigma_{p^h q}(a)\) for every \(h\ge0\).
\item[iii)] For every \(q\), there is a nonzero polynomial of degree less than \(bq^{N+2}/2\) whose nonvanishing implies equality of all ranks at level \(q\) with the generic ranks. If the ranks agree, \(\Delta(a)\le D/(4q^2)\). This estimate also holds if \([k_0(a):k_0]>bq^L\), where \(L=N\) in the homogeneous case of fixed variable degree and \(L=N+1\) otherwise.
\item[iv)] If \(m=[k_0(a):k_0]\ge b\), then \(0\le\Delta(a)\le (Dp^2/4)(b/m)^{2/L}\). Consequently, infinitely many algebraic parameters with a strict rank drop at some level yield a strictly increasing sequence of signatures tending to the generic signature.
\end{enumerate}
\end{theorem}
\begin{proof}
\textup{i)} Ranks of multiplication by \(f_T^j\) cannot increase under specialization. Consequently the colength inequalities hold at every mesh point and hence, by continuity, on the whole interval. By \eqref{eq:integral}, equality of the signatures is equivalent to equality of the integrals. Since the profiles are continuous and ordered, this is equivalent to equality of the profiles, which in turn is equivalent to equality at every Frobenius node by density.

\textup{ii)} The difference \(H_{f_a}-H_{f_\eta}\) is nonnegative, vanishes at both endpoints, and is \(D\)-Lipschitz, since each profile has slopes in \([0,D]\). A height \(c/q^N\) at a node therefore gives a triangular lower bound with slopes \(\pm D\), supported inside the interval. Twice its area is \(2c^2/(Dq^{2N})\). Applying the same argument to the interpolants on a refined grid gives the remaining assertion.

\textup{iii)} For \(1\le j<q\), choose a nonzero generic maximal-rank minor (or 1 if the rank is zero). Its degree is at most \(bjq^N\), so their product has degree at most \(bq^{N+1}(q-1)/2\). In the homogeneous case multiplication by \(f_T^j\) maps each graded component into a single graded component. A monomial of prescribed degree in \(B_q\) is determined by its first \(N-1\) exponents, so each graded component has dimension at most \(q^{N-1}\). Each matrix entry has parameter degree at most \(bj\). Choosing a nonzero generic maximal-rank minor in every graded block therefore gives degree at most \(bjq^{N-1}\) for each such minor. An algebraic parameter of degree greater than every chosen minor's degree cannot be a zero of any of them. Thus the stated degree threshold suffices. If the ranks agree, so do \(\sigma_q\); \eqref{eq:error} bounds the deficit by \(D/(4q^2)\).

\textup{iv)} For \(m>b\), take the largest \(p\)-power \(q\) with \(bq^L<m\). Then \(m\le b(pq)^L\), which yields the desired inequality. If \(m=b\), the inequality follows from \(\Delta(a)\le1\). There are finitely many algebraic parameters of bounded degree over a finite field. Hence the positive deficits along the given infinite set tend to zero as degrees tend to infinity and admit a strictly decreasing subsequence.
\end{proof}

\section{Primitive modules and their graded structure}
We construct two graded modules whose homology under coordinate squaring will determine the odd Jordan multiplicities in Section 4.

\subsection{Primitive modules and coordinate squaring}
In Sections 3--5 let \(k\) be algebraically closed of characteristic two, let \(S=k[x,y,z]\) with its standard grading, and put \(B_q=S/(x^q,y^q,z^q)\). Extension of perfect coefficient fields preserves the ranks of the multiplication matrices, hence the splitting numbers and signatures. For a graded module \(M\), the shift \(M\sh h\) raises degrees by \(h\).

Let \(T\) be a homogeneous nilpotent \(S\)-linear endomorphism of a finite-dimensional graded \(S\)-module \(V\). Define its primitive module of length \(r\) by
\[
 P_r(T;V)=\frac{\ker T^r}{\ker T^{r-1}+T\ker T^{r+1}},\qquad r\ge1.
\]
On a single Jordan chain of length \(l\), this quotient is one-dimensional if \(r=l\) and zero otherwise. Thus its dimension counts length-\(r\) blocks. If \(D^2=0\) on a module \(M\), write \(\mathsf H(M,D)=\ker D/\im D\).

For \(Q=2^h\) let \(\phi_Q:S\to S\) fix \(k\) and raise the three coordinates to their \(Q\)th powers. Put \(\cF^h(M)=S\otimes_{\phi_Q,S}M\) and \(\cF=\cF^1\). The basis of monomials with exponents less than \(Q\) gives the graded decomposition
\[
 \cF^h(M)=\bigoplus_{0\le i,j,l<Q}x^iy^jz^l\otimes M,
 \qquad \deg(x^iy^jz^l\otimes v)=i+j+l+Q\deg v.
\]
In particular, this extension is exact and commutes with kernels, images and primitive quotients. The grading also gives
\[
 \cF^h(M\sh r)\simeq \cF^h(M)\sh{Qr},\qquad
 \cF^h(B_q)\simeq B_{Qq}.
\] Unlike absolute Frobenius, \(\phi_Q\) fixes coefficients. The identity \(g_a^Q=\phi_Q(g_{a^Q})\) therefore identifies multiplication by \(g_a^Q\) on \(B_{Qq}\) with the extension of multiplication by \(g_{a^Q}\) on \(B_q\).
The following lemma relates primitive modules for a nilpotent operator and its square.
\begin{lemma}\label{lem:primitive}
If \(\deg T=\delta\), the operator induced by \(T\) on \(P_s(T^2;V)\) has square zero and
\[
 \mathsf H(P_s(T^2;V),T)\simeq P_{2s-1}(T;V)\oplus P_{2s+1}(T;V)\sh\delta.
\]
In particular, for the graded sum
\[
 \cO(T;V)=\bigoplus_{j\ge0}P_{2j+1}(T;V)\sh{j\delta},
\]
one has \(\mathsf H(\cO(T^2;V),T)\simeq\cO(T;V)\) and \(\dim_k\cO(T;V)\) equals the number of odd Jordan blocks.
\end{lemma}
\begin{proof}
Write \(K_i=\ker T^i\), \(r=2s\) and \(D=K_{r-2}+T^2K_{r+2}\). Then \(P_s(T^2;V)=K_r/D\) and \(T^2K_r\subseteq D\). The maps from the two primitive quotients are \([u]\mapsto[u]\) for \(u\in K_{r-1}\) and \([w]\mapsto[Tw]\) for \(w\in K_{r+1}\). The denominator of the first maps to zero or boundaries, since \(K_{r-2}\subseteq D\) and \(TK_r\) consists of boundaries. For the second, adding \(K_r\) changes the class by a boundary, and adding \(TK_{r+2}\) changes it by an element of \(D\). Thus both maps are well defined on homology and are graded \(S\)-linear with the indicated shifts.

To see that their direct sum is an isomorphism, it suffices to consider a Jordan chain. On a chain with head \(v\), the quotient vanishes except for lengths \(r-1,r,r+1\); there it is respectively the line \([v]\), the two-term complex \([v]\mapsto[Tv]\), and the line \([Tv]\). This proves the first isomorphism. Taking the direct sum over odd \(s=2j+1\) gives the shifts \(2j\delta\) and \((2j+1)\delta\), exactly those in the displayed sum.
\end{proof}

We use perfect symmetric graded pairings on finite-length \(S\)-modules. Such a pairing has degree \(h\) if it pairs complementary degrees \(i,h-i\) perfectly and vanishes on other pairs of degrees. It is \(S\)-balanced if \(\langle sm,n\rangle=\langle m,sn\rangle\) for all \(s\in S\). Multiplication by any polynomial is then self-adjoint. If a self-adjoint endomorphism \(D\) has square zero, \((\ker D)^\perp=\im D\); consequently the induced pairing on \(\mathsf H(M,D)\) is perfect. Moreover, rank--nullity gives
\[
 \dim_k \mathsf H(M,D)=\dim_k M-2\rank D.
\] In particular, an element in degree \(i\) is zero if and only if it pairs to zero with a spanning set in degree \(h-i\). We will use this coefficient test in the rest of this section and in Section 4.

\subsection{The module \texorpdfstring{\(P_b\)}{P-b}}
The recurrence starts with the homology of multiplication by $g_b$ on $B_4$.
For \(b\ne0\), let \(P_b\) be the graded \(S\)-module on four generators \(u,v,w,t\) in degree zero, with linear relations
\begin{equation}\label{eq:linear}
\begin{aligned}
 xu+yv+zw&=0,\\
 yu+zv+(b+1)xw+xt&=0,\\
 zu+xv+(b^2+b+1)yw+yt&=0,\\
 b^2xu+b(b+1)zw+zt&=0,
\end{aligned}
\end{equation}
and quadratic relations
\begin{equation}\label{eq:quadratic}
 xyu+x^2w=0,\quad xyv+y^2w=0,\quad xyw=0,\quad xyt+y^2u+x^2v=0.
\end{equation}
For clarity, the presentation can also be written over \(R_0=k[x,y]\). The action of \(z\) on the ordered generators is given by the matrix \(Z_b\), and the quadratic relation matrix is \({\mathsf Q}\), where
\[
 Z_b=\begin{pmatrix}
 0&y&x&bx\\ x&0&y&(b^2+b)y\\ (b^2+b+1)y&(b+1)x&0&0\\ y&x&0&0
 \end{pmatrix},\qquad
 {\mathsf Q}=\begin{pmatrix}
 xy&0&0&y^2\\0&xy&0&x^2\\x^2&y^2&xy&0\\0&0&0&xy
 \end{pmatrix}.
\]
In particular, writing \(W=x^3+y^3\), one has
\[
 [Z_b,{\mathsf Q}]=WI_4+{\mathsf Q}K,
 \qquad Ku=yw,\quad Kv=xw,\quad Kw=0,\quad Kt=xu+yv.
\]
Thus imposing the quadratic relations forces \(W\) to annihilate the module, and \(Z_b\) preserves \({\mathsf Q}R_0^4+WR_0^4\). Consequently the two presentations agree:
\[
 P_b=R_0^4/({\mathsf Q}R_0^4+WR_0^4).
\]
The next proposition identifies $P_b$ with this homology and determines its degree-zero endomorphisms.
\begin{proposition}\label{prop:seed} Let \(b\ne0\). Then the following statements hold.
\begin{enumerate}
\item[i)] The Hilbert function of \(P_b\) is \((4,8,8,4)\), and \(P_b\) admits a perfect symmetric \(S\)-balanced pairing of degree three.
\item[ii)] \(\End_S^0(P_b)=k\), where the superscript denotes degree-preserving maps.
\item[iii)] The cubics
\begin{equation}\label{eq:cubics}
\begin{aligned}
 u_b&=(b+1)xy^2+x^2z+yz^2,&v_b&=(b+1)x^2y+y^2z+xz^2,\\
 w_b&=x^3+y^3,&t_b&=z^3+bxyz+b^2x^3
\end{aligned}
\end{equation}
induce a graded \(S\)-module isomorphism \(P_b\sh3\simeq \mathsf H(B_4,g_b)\). The pairing transported from the homology is the coefficient of \((xyz)^3\) in the product of representatives in \(B_4\).
\end{enumerate}
\end{proposition}
\begin{proof}
\textup{i)} Since \(\det {\mathsf Q}=(xy)^4\) and \(\gcd(W,xy)=1\), multiplication by \(W\) is injective on \(\operatorname{coker}{\mathsf Q}\): if \(Wf={\mathsf Q}h\), multiplying by the adjugate of \({\mathsf Q}\) shows that every entry of \(h\) is divisible by \(W\). Since \({\mathsf Q}\) is injective on \(R_0^4\), the Hilbert series of \(P_b\) is therefore \(4(1-s^2)(1-s^3)/(1-s)^2=4+8s+8s^2+4s^3\).

Put \(C=k[x,y]/((xy)^2,W)\), an Artinian complete intersection of length 12. Its socle is spanned by \(x^4y=xy^4\) in degree five. Normalize its residue functional \(\lambda\) by \(\lambda(x^4y)=1\). As \({\mathsf Q}^2=(xy)^2I_4\), we have \(P_b=C^4/\im {\mathsf Q}\) and \(\im {\mathsf Q}\subseteq\ker {\mathsf Q}\) in \(C^4\). Since \(\dim_k C^4=48\) and \(\dim_k P_b=24\), rank--nullity gives \(\dim_k\im {\mathsf Q}=\dim_k\ker {\mathsf Q}=24\). Thus \(\im {\mathsf Q}=\ker {\mathsf Q}\). With
\[
 H_0=\begin{pmatrix}0&1&0&0\\1&0&0&0\\0&0&0&1\\0&0&1&0\end{pmatrix},
\]
the form \(\lambda(f^{\mathsf T}H_0{\mathsf Q}h)\) on \(C^4\) is symmetric by the identity \({\mathsf Q}^{\mathsf T}H_0=H_0{\mathsf Q}\). The perfect socle pairing of \(C\) and the invertibility of \(H_0\) identify its radical with \(\ker {\mathsf Q}\). Since this is \(\im {\mathsf Q}\), the form descends to a perfect symmetric pairing on \(P_b\). Its degree is three because \({\mathsf Q}\) has degree two and \(\lambda\) has degree five. To check the \(S\)-balance it remains to consider multiplication by \(z\). The identities \(K{\mathsf Q}={\mathsf Q}K\) and \((Z_b+K)^{\mathsf T}H_0=H_0Z_b\), together with the commutator identity above, give \(Z_b^{\mathsf T}H_0{\mathsf Q}-H_0{\mathsf Q}Z_b=WH_0=0\) in \(C\), which proves \(S\)-balance.

\textup{ii)} For any nonzero \(a\), the plane quartic \(g_a=0\) is smooth: its partial derivatives are \(z(x^2+yz),z(y^2+xz),x^3+y^3\). On \(z=0\) their common zeros have \(xy\ne0\) and \(g_a=ax^2y^2\ne0\); on \(z=1\) they satisfy \(y=x^2,x^4=x\), and the quartic has value one at the origin and value \(a\) at the other three points. Hence the smooth plane curve is integral. 

A degree-zero endomorphism of \(P_b\) is determined by its constant matrix on the four generators; preservation of the linear relations induces an endomorphism of \(N_b=\operatorname{coker}(zI_4+Z_b)\). The determinant of this matrix is \(g_{b^4}\). Put \(C_b=V_+(g_{b^4})\subseteq\mathbb P_k^2\). The adjugate identity shows that \(g_{b^4}\) annihilates \(N_b\). Along \(C_b\) the matrix has rank exactly three, since vanishing of all its cofactors would force all partial derivatives of its determinant to vanish. Locally, an invertible minor of order three reduces the presentation to a single relation given by the determinant up to a unit. Consequently the sheaf associated with \(N_b\) is a line bundle \(\mathcal L_b\) on \(C_b\). Since \(C_b\) is integral and projective over \(k\), we have
\[
 \End_{C_b}(\mathcal L_b)\simeq H^0(C_b,\cO_{C_b})=k.
\] The length-one free resolution gives \(\operatorname{depth}N_b=2\); an endomorphism inducing the zero sheaf map therefore has zero image, as its image would have finite length. Subtracting the corresponding scalar map shows that the constant generator matrix is scalar. This proves \(\End_S^0(P_b)=k\).

\textup{iii)} Multiplication by \(g_b\) on \(B_4\) is square zero and is injective in degree zero; in degree one, the coefficient rows \(xy^3z,x^3yz,xyz^3\) for the source basis \(x,y,z\) give an invertible matrix. In degree two, the columns \(xy,z^2,yz,xz,y^2,x^2\) and rows \(x^3y^3,x^3z^3,xy^2z^3,x^2yz^3,xy^3z^2,x^2y^3z\) give a triangular minor with diagonal \((b,1,1,1,1,1)\). The perfect socle pairing on \(B_4\) identifies the remaining graded multiplication maps with the transposes of those just considered. Thus the ranks are \((1,3,6,6,3,1)\) in degrees zero through five, and the homology dimensions are \((4,8,8,4)\) in degrees three through six. The cubics \eqref{eq:cubics} are cycles. Substitution in the four linear relations \eqref{eq:linear}, before passing to \(B_4\), gives
\[
 0,\quad(b^2+b+1)x^4,\quad(b^2+b+1)y^4,\quad
 (b^2+b+1)z^4+b(b+1)g_b.
\]
Substitution in \eqref{eq:quadratic} gives \(yg_b,xg_b,0,zg_b\) in \(B_4\). Hence the cubics induce a graded homomorphism \(P_b\sh3\to \mathsf H(B_4,g_b)\). Pulling back the perfect homology pairing gives a balanced degree-three form on \(P_b\), after removing the shift. By the perfect pairing just constructed and \(\End_S^0(P_b)=k\), every such form is a scalar multiple of that pairing. The value \([(xyz)^3]xyz\,t_b^2=b^2\ne0\) shows the scalar is nonzero. The pullback is therefore nondegenerate, which implies injectivity. Equality of dimensions now gives the desired isomorphism. We henceforth use the transported pairing.
\end{proof}

\subsection{The apolar algebra \texorpdfstring{\(A_a\)}{A-a}}
We introduce a second module for the case $a=b^2$ in the transition theorem of Section 4.
For \(a\ne0\), let \(\Theta_a:S_5\to k\) take value one on
\[
 x^3z^2,\quad y^3z^2,\quad x^2y^2z,\quad xyz^3,
\]
value \(a+1\) on \(z^5\), and zero on the other degree-five monomials. Its apolar ideal is the homogeneous ideal with degree-\(i\) part \(\{f\in S_i:\Theta_a(fS_{5-i})=0\}\) for \(0\le i\le5\) and \(S_i\) for \(i>5\). Set \(A_a=S/\Ann(\Theta_a)\). For background on apolarity and Macaulay inverse systems, see \cite{IK}. By definition, the pairing \((f,h)\mapsto\Theta_a(fh)\) on \(A_a\) is perfect and balanced of degree five. The following description of its ideal is essential for the transition computation.
\begin{proposition}\label{prop:apolar}
Put \(J=((g_a)_x,(g_a)_y,(g_a)_z)\) and \(h_a=z^3+xyz+ay^3\). Then the following statements hold.
\begin{enumerate}
\item[i)] The seven reduced points of \(\Proj(S/J)\) are
\[
 P_0=(0:0:1),\quad Q_\rho=(\rho:\rho^2:1),\quad R_\rho=(\rho:1:0),\qquad \rho^3=1.
\]
\item[ii)] The functional on \(S_6\)
\[
 \Res_a(f)=af(P_0)+\sum_{\rho^3=1}(f(Q_\rho)+f(R_\rho))
\]
annihilates \(J_6+g_aS_2\) and satisfies \(\Res_a((xyz)^2)=1\). The quotient \((S/(J,g_a))_6\) has dimension one. If \(\mathcal D=y^2\partial_x+x^2\partial_y+z^2\partial_z\), then \(\Theta_a(f)=\Res_a(\mathcal D f)\) for \(f\in S_5\), \(\mathcal D h_a=g_a\) and \(\mathcal D^2=0\).
\item[iii)] One has
\[
 \Ann(\Theta_a)=(J,h_a,g_a),
\]
and the Hilbert function of \(A_a\) is \((1,3,6,6,3,1)\).
\end{enumerate}
\end{proposition}
\begin{proof}
\textup{i)} The generators of \(J\) are the maximal minors of
\(\left(\begin{smallmatrix}x&y^2\\y&x^2\\z&z^2\end{smallmatrix}\right)\).
Their common projective zeros are precisely the seven displayed points. The ideal has height two, and the Hilbert--Burch theorem \cite[Theorem 20.15]{Eis} gives the resolution
\[
 0\to S(-4)\oplus S(-5)\to S(-3)^3\to S\to S/J\to0.
\]
Thus \(S/J\) is Cohen--Macaulay of degree seven, with Hilbert function \(1,3,6,7,7,\ldots\). The seven distinct points exhaust the degree; the ideal is saturated and reduced. Evaluation is injective in degree two and onto \(k^7\) in every degree at least three. The only relation on evaluations of quadrics is
\begin{equation}\label{eq:eval}
 f(P_0)+\sum_{\rho^3=1}\big(f(Q_\rho)+\rho^2 f(R_\rho)\big)=0\qquad(f\in S_2).
\end{equation}
Indeed it follows on the six monomials from \(\sum_{\rho^3=1}\rho^i=1\) if \(3\mid i\), and zero otherwise.

\textup{ii)} The values of \(g_a\) are \(1,a,a\rho^2\) at the three kinds of points. In particular \(g_a\) is regular on \(S/J\), the relation \eqref{eq:eval} gives \(\Res_a(g_aS_2)=0\), and the Hilbert function of \(S/(J,g_a)\) is \((1,3,6,7,6,4,1)\). Evaluation at the seven points also gives the normalization of \(\Res_a\). At these points the vector defining \(\mathcal D\) is radial with multipliers \(1,1,\rho^2\), respectively. Euler's formula in degree five gives
\[
 \Res_a(\mathcal D f)=af(P_0)+\sum_{\rho^3=1}(f(Q_\rho)+\rho^2f(R_\rho))=\Theta_a(f),
\]
where the last equality is checked on degree-five monomials by the same root-of-unity sum. Direct differentiation gives \(\mathcal D h_a=g_a\) and \(\mathcal D^2=0\).

\textup{iii)} All seven weights of this quintic functional are nonzero. Injectivity of evaluation in degree two and surjectivity in degree three imply injectivity of the pairing map \(S_2\to S_3^*\); the same argument applies to \(S_1\to S_4^*\). Pairing symmetry gives the asserted Hilbert function and length 20. To identify the degree-three annihilator, consider the pairing between the evaluations of cubics and quadrics in \(k^7\), with diagonal weights given by the displayed formula for \(\Theta_a\). The cubic evaluation map is surjective with kernel \(J_3\), and the image of the quadratic evaluation map has dimension six. Since the seven weights are nonzero, its orthogonal complement has dimension one. The evaluations of \(h_a\), namely \(1,a,a\) at the three kinds of points, belong to this complement by \eqref{eq:eval}. They are nonzero, and hence \(\Ann(\Theta_a)_3=J_3\oplus kh_a\). As \(h_a\) is regular on \(S/J\), the quotient by \((J,h_a)\) has Hilbert function \((1,3,6,6,4,1)\). Point evaluation gives
\[
 xg_a\equiv y^2h_a,\qquad yg_a\equiv x^2h_a,\qquad zg_a\equiv z^2h_a\pmod J.
\]
The class of \(g_a\) in this quotient is nonzero. Indeed, otherwise \(g_a/h_a\) on the seven points, with values \(1,1,\rho^2\), would be the values of a linear form. The first four points force that linear form to be \(z\), contradicting the values at \(R_\rho\). Thus the class of \(g_a\) spans a degree-four socle submodule. By the description of the degree-three annihilator, \((J,h_a)\subseteq\Ann(\Theta_a)\). The displayed congruences show that all linear multiples of \(g_a\) belong to \((J,h_a)\), so \(g_a\) also annihilates \(\Theta_a\). Thus the ideal \((J,h_a,g_a)\) is contained in the apolar ideal; the two quotients have the same length 20, proving equality.
\end{proof}

\section{Odd Jordan multiplicities of the Brenner--Monsky quartics}
By Lemma~\ref{lem:primitive}, the odd Jordan multiplicities can be computed from the homology of the two modules constructed in Section 3 after coordinate squaring.
\subsection{The homological transition theorem}
Every quartic annihilates \(P_b\) by degree, and \(g_{a^2}\) annihilates \(A_{a^2}\) by Proposition~\ref{prop:apolar}. Hence \(g_a^2=\phi_2(g_{a^2})\) acts as zero on \(\cF(P_b)\) and \(\cF(A_{a^2})\). We now prove the transition formulas which close the recurrence on these two types of modules. We call the transition from \(P_b\) resonant when \(a=b^2\).
\begin{theorem}\label{thm:transition}
For nonzero \(a,b\), the following graded \(S\)-module isomorphisms hold.
\begin{enumerate}
\item[i)] \[
 \mathsf H(\cF(P_b),g_a)\simeq
 \begin{cases}
 (P_b\sh3)^{\oplus2},&a\ne b^2,\\
 P_b\sh3\oplus A_a\sh1\oplus A_a\sh3,&a=b^2,
 \end{cases}
\]
\item[ii)] \[
 \mathsf H(\cF(A_{a^2}),g_a)\simeq P_a\sh5.
\]
\end{enumerate}
\end{theorem}
\begin{proof}
\textup{i)} We compute ranks and construct summands over the two parameter loci $a=b^2$ and $a\ne b^2$.
Write \((c_1,c_2,c_3,c_4)=(u_b,v_b,w_b,t_b)\) as in \eqref{eq:cubics}, and write \(f_j=c_j(x^2,y^2,z^2)\) for their representatives in \(B_8\). In \(\cF(P_b)\) these are generators of degree zero (the representative in \(B_8\) has degree six). We use \(\mathbf x^\alpha\) for a monomial with exponent triple \(\alpha\), and \(|\alpha|\) for its total degree. By Proposition~\ref{prop:seed} and exactness of coordinate extension,
\[
 \cF(P_b)\sh6\simeq \mathsf H(B_8,\phi_2(g_b)).
\]
The socle pairing of \(B_8\), of degree \(21\), induces a perfect pairing on this homology. Products of cycle representatives are therefore independent of the choices of representatives after coefficient extraction at \((xyz)^7\). Removing the two shifts of degree six gives a perfect pairing of degree nine on \(\cF(P_b)\). At scale \(Q=2^h\) the analogous coefficient is \([(xyz)^{4Q-1}]\) in \(B_{4Q}\).

The matrix of the pairing through multiplication by \(g_a\), using spanning monomial multiples of the four generators, is
\begin{equation}\label{eq:rankregular}
 D_i[(j,\alpha),(l,\beta)]=[(xyz)^7]\mathbf x^{\alpha+\beta}g_a f_jf_l,
 \qquad |\alpha|=i,\quad |\beta|=5-i.
\end{equation}
By perfectness its rank equals the rank of multiplication in degree \(i\). The complementary degrees give transposed matrices. Let \(\Delta=a+b^2\). The pivot counts in the three matrices are
\[
\begin{array}{c|c|rrr}
\text{condition}&\text{coefficient ring}&i=0&i=1&i=2\\\hline
\Delta=0&\F_2[b^{\pm1}]&4&11&17\\
\Delta\ne0&\F_2[b^{\pm1},\Delta^{\pm1}]&4&12&20
\end{array}
\]
To compute the ranks, order the rows and columns by generator index and then by increasing lexicographic exponent triple. For each matrix choose the first nonzero entry in row order which is a single Laurent monomial, move its row and column to the first position, and call the entry \(P\). Replace the remaining matrix by \((D_{ij}-D_{i1}D_{1j}/P)_{i,j>1}\). Iterate until the residual matrix is zero. The numbers of pivots are those in the table. At each step the pivot is a unit in the indicated Laurent polynomial ring; after the stated number of steps the remaining matrix is zero. Each entry in \eqref{eq:rankregular} is obtained by summing, over terms \(g_a=\sum_w d_w\mathbf x^w\), the quantities
\[
 d_w[\mathbf x^{((7,7,7)-\alpha-\beta-w)/2}]c_jc_l,
\]
with a nonintegral or negative exponent interpreted as zero and \(a=b^2+\Delta\) in the nonresonant case. Only Laurent monomial units are inverted, so the ranks hold after every specialization on the indicated loci. The entry formula and the stated elimination rule provide an exact procedure for checking the pivot counts. The supplementary Macaulay2 script \texttt{ACC\_verification.m2} carries out this calculation over the Laurent polynomial rings and records the pivot positions and units, together with the zero residual matrices. Doubling the sums of the three columns gives ranks 64 and 72, respectively. Since \(\dim_k\cF(P_b)=192\), the corresponding homology dimensions are 64 and 48.

To construct copies of \(P_b\sh3\) in homology, we seek four cycles of degree three satisfying \eqref{eq:linear} and \eqref{eq:quadratic} modulo boundaries. For the following calculation we order the generators as
\[
 (t+(b+1)w,w,u,v).
\]
In the formulas below write \(f_u,f_v,f_w,f_t\) for the extended original generators of \(\cF(P_b)\), and use \(\Delta=a+b^2\) and \(\varepsilon=\Delta/b^2\). Recall that \(W=x^3+y^3\). Consider the families
\begin{align*}
 B_0&=(yz^2+xy^2)f_u+(xz^2+x^2y)f_v+\big((1+\varepsilon)(z^3+xyz)+\Delta x^3\big)f_w,\\
 B_1&=\varepsilon Wf_w,\\
 B_2&=Wf_v+(1+\varepsilon)(yz^2+x^2z)f_w,\\
 B_3&=y^3f_u+xy^2f_v+((1+\varepsilon)y^2z+\varepsilon xz^2)f_w,\\
 A_0&=(1+b^2)xy^2f_u+x^2yf_v\\
 &\qquad+\big((1+\varepsilon)z^3+\Delta y^3+(b+\varepsilon+\Delta)xyz+b^2x^3\big)f_w+xyzf_t,\\
 A_1&=xy^2f_u+x^2yf_v+((1+\varepsilon)W+xyz)f_w,\\
 A_2&=xz^2f_u+(W+xyz)f_v+(\varepsilon yz^2+\Delta xy^2+(1+\varepsilon)x^2z)f_w,\\
 A_3&=(y^3+xyz)f_u+(yz^2+xy^2)f_v+\big((1+\varepsilon)(y^2z+xz^2)+\Delta x^2y\big)f_w.
\end{align*}
We claim that all eight elements are cycles and that the defining relations of \(P_b\) hold for their classes. For a family \(F=(F_0,F_1,F_2,F_3)\) in the chosen generator order, the four expressions from \eqref{eq:linear} are
\begin{align*}
 L_0(F)&=zF_0+xF_2+(1+b^2)yF_3,&L_1(F)&=zF_1+xF_2+yF_3,\\
 L_2(F)&=xF_0+yF_2+zF_3,&L_3(F)&=yF_0+b^2yF_1+zF_2+xF_3.
\end{align*}
The following table gives elements whose products by \(g_a\) are \(L_i(B)\) and \(L_i(A)\), respectively:
\[
\begin{array}{c|ll}
 i&B&A\\\hline
0&(b+\varepsilon+\Delta)f_w+f_t&(1+b^2+\varepsilon)f_w\\
1&f_w&0\\2&f_u&0\\3&f_v&0
\end{array}
\]
Similarly, the four quadratic expressions are
\begin{align*}
 Q_0(F)&=xyF_2+x^2F_1,& Q_1(F)&=xyF_3+y^2F_1,\\
 Q_2(F)&=xyF_1,& Q_3(F)&=y^2F_2+x^2F_3+xy(F_0+(b+1)F_1).
\end{align*}
For both families they are boundaries: the following table gives the elements whose products by \(g_a b^{-2}\) equal these expressions.
\[
\begin{array}{c|l}
 i&B\\\hline
0&xf_u+(1+b+b^2+\Delta)yf_w+yf_t+zf_v\\
1&(1+b+\Delta)xf_w+xf_t+yf_v+zf_u\\
2&xf_v+yf_u+zf_w\\
3&(1+b)xf_v+(1+b+b^2)yf_u+(1+\Delta)zf_w+zf_t
\end{array}
\]
\[
\begin{array}{c|l}
 i&A\\\hline
0&xf_u+(1+b+\Delta)yf_w+yf_t+zf_v\\
1&(1+b+b^2+\Delta)xf_w+xf_t+yf_v+zf_u\\
2&xf_v+yf_u+zf_w\\
3&(1+b)xf_v+(1+b+b^2)yf_u+(1+b^2+\Delta)zf_w+zf_t
\end{array}
\]
We verify the claim by means of the perfect pairing on \(\cF(P_b)\). Substitute the cubics \eqref{eq:cubics} with squared coordinates for the four \(f_i\). To verify that a homogeneous element \(D\) of degree \(j\) in \(\cF(P_b)\) is zero, it suffices to compute
\begin{equation}\label{eq:test}
 [(xyz)^7]D\,m f_i
\end{equation}
for each of the four generators \(f_i\) and all monomials \(m\) of degree \(9-j\). For example, for the second linear relation of the family \(B\), the element to test is
\[
 D=zB_1+xB_2+yB_3+g_af_w.
\]
Substituting the displayed expressions and using \(\varepsilon b^2=\Delta\), the coefficients in \eqref{eq:test} vanish for \(|m|=5\). Thus \(zB_1+xB_2+yB_3=g_af_w\) in \(\cF(P_b)\). Applying the same coefficient test to each expression in the three tables (as implemented in the supplementary script) gives zero for \(D=g_a A_i,g_a B_i\) (\(j=7\)), for the differences in the linear identities (\(j=4\)), and for the differences in the quadratic identities (\(j=5\)). Consequently both families induce graded \(S\)-linear maps \(P_b\sh3\to \mathsf H(\cF(P_b),g_a)\).

Pull back the homology pairing along the two maps. Each diagonal or mixed form, after removing the shifts, is a scalar multiple of the pairing on \(P_b\) by Proposition~\ref{prop:seed}. The scalars are determined by the following coefficient values in \(B_8\):
\[
 [(xyz)^7]xyz B_0^2=0,\qquad [(xyz)^7]xyz A_0^2=b^2,\qquad
 [(xyz)^7]xyz B_0A_0=\Delta.
\]
For the first generator \(t+(b+1)w\) in the seed, the corresponding value in \(B_4\) is \(b^2\). The square computations use \(f_u^2=f_v^2=f_w^2=0\) and \(f_t^2=b^2(xyz)^4\). Hence the pulled-back form on the sum of the two copies is represented, relative to the seed form, by
\[
 \begin{pmatrix}0&\Delta/b^2\\\Delta/b^2&1\end{pmatrix}.
\]
The map defined by \(A\) is injective with nondegenerate image for every parameter. If \(\Delta\ne0\), the matrix is invertible; hence the sum of the two maps is injective. Both sides have dimension 48, proving (i) for \(a\ne b^2\).

Now assume \(a=b^2\) and retain the copy of \(P_b\sh3\) in homology defined by \(A\). To describe its orthogonal complement, consider
\begin{align*}
 F_0&=zf_w+yf_u+xf_v,\\
 F_2&=(y^2z+xz^2)f_v+\big((b^2+b+1)x^3+(b+1)y^3\big)f_w+Wf_t,\\
 F_2^{\perp}&=F_2+(1+b^2)A_1.
\end{align*}
The elements \(F_0,F_2\) are cycles by \eqref{eq:test} in degrees five and seven, respectively. The squared coordinate presentation has all its relation coefficients in \(k[x^2,y^2,z^2]\), so each partial derivative preserves the relations of \(\cF(P_b)\). The identity
\[
 \partial_i(g_aF)+g_a\partial_iF=(g_a)_i F
\]
shows that, for a cycle \(F\), the element \((g_a)_iF=g_a\partial_iF\) is a boundary. Thus each partial derivative \((g_a)_i\) annihilates homology. Multiplication by \(g_a\) itself annihilates homology as well. By Proposition~\ref{prop:apolar}, to construct maps from \(A_a\) it remains to check \(h_a\). The needed identities in \(\cF(P_b)\) are
\[
 h_aF_0=g_a((b+1)f_w+f_t),\qquad
 h_aF_2=g_a(y^2f_v+(b^2+b)z^2f_w+z^2f_t).
\]
Indeed \eqref{eq:test} applied to the two differences in degrees four and six gives zero in each case. Thus the two cycles define maps from \(A_a\sh1\) and \(A_a\sh3\). The correction by \(A_1\) preserves these relations: \(A_1\) is the image of \(w\in P_b\), and in \(B_4\) one has \(h_aw_b=g_b(z^2+bxy)\). The same partial-derivative homotopy applies to \(\mathsf H(B_4,g_b)\); the derivatives of \(g_b\) and \(g_a\) agree, and every quartic annihilates \(P_b\). Hence \(\Ann(\Theta_a)\) annihilates the class of \(w\).

The pairing on the homology has degree nine and the image of \(P_b\sh3\) occupies degrees three through six. Since \(F_0\) has degree one, it is orthogonal to \(P_b\sh3\); by balance and $S$-stability, so are its multiples. By homogeneity, \(F_2\) can pair only with the degree-six part of the image of \(P_b\sh3\). This part has basis
\[
 E_0=z^3(A_0+(b+1)A_1),\quad E_1=y^3A_2,\quad E_2=y^3A_3,\quad E_3=x^2yA_2.
\]
Indeed pairing with the four generators in the chosen order gives the seed Gram matrix
\[
 \begin{pmatrix}b^3+b^2&0&0&1\\b^2&0&0&0\\0&0&1&0\\0&1&0&0\end{pmatrix},
\]
whose determinant is \(b^2\ne0\). Coefficient extraction gives
\[
 (\langle F_2,E_i\rangle)_{i=0}^3=(b^4+b^2,0,0,0),\qquad
 (\langle A_1,E_i\rangle)_{i=0}^3=(b^2,0,0,0).
\]
Thus \(F_2^\perp\) and all its multiples are orthogonal to the image of \(P_b\sh3\). The representatives \(F_0,F_2,A_1\) have square zero in \(B_8\). By the balanced pairing, the pairings of any two polynomial multiples of the same representative vanish; hence the diagonal pairing blocks for the two new maps vanish. The mixed pairing is a balanced degree-five form on \(A_a\). Since the top degree has dimension one, this form is a scalar multiple of \(\Theta_a\), and
\[
 [(xyz)^7]x^3z^2 F_0F_2=1
\]
shows the scalar equals one; the correction does not change it, by orthogonality. The pairing on the direct sum \(A_a\sh1\oplus A_a\sh3\) thus has zero diagonal blocks and perfect off-diagonal blocks given by \((f,h)\mapsto\Theta_a(fh)\). It is nondegenerate, which proves injectivity of the combined map. Its image has dimension 40 and is orthogonal to the nondegenerate image of \(P_b\sh3\) of dimension 24. Their sum is therefore the full homology.

\textup{ii)} Put \(\widetilde A=\cF(A_{a^2})\). Proposition~\ref{prop:apolar} identifies \(\widetilde A\) with the quotient by the squares of \(g_a,(g_a)_x,(g_a)_y,(g_a)_z,h_a\). Its socle functional \(\Phi_a\) in degree thirteen is zero on monomials except
\[
 \Phi_a(\mathbf x^{2\nu+(1,1,1)})=\Theta_{a^2}(\mathbf x^\nu),\qquad |\nu|=5.
\]
Equivalently, the only degree-thirteen monomials on which the functional can be nonzero are
\[
\begin{array}{c|ccccc}
 m&x^7yz^5&xy^7z^5&x^5y^5z^3&x^3y^3z^7&xyz^{11}\\\hline
 \Phi_a(m)&1&1&1&1&a^2+1
\end{array}
\]
The free coordinate basis gives a perfect multiplication pairing. For \(0\le i\le4\), the ranks are computed on the matrices
\[
 C_i(\alpha,\beta)=\Phi_a(\mathbf x^{\alpha+\beta}g_a),\qquad |\alpha|=i,\quad |\beta|=9-i.
\]
The monomial-pivot reduction used for \eqref{eq:rankregular}, now over \(\F_2[a^{\pm1}]\) with the exponent triples in increasing lexicographic order, gives
\[
 \begin{array}{c|rrrrr}i&0&1&2&3&4\\\hline
 \rank C_i&1&3&6&10&14
 \end{array}
\]
In each matrix the residual matrix is zero after the indicated number of unit pivots, so the ranks hold for every nonzero specialization. Transposition gives the remaining ranks, and the full rank is 68. Since \(\dim_k \widetilde A=160\),
\[
 \dim_k \mathsf H(\widetilde A,g_a)=160-2\cdot68=24.
\]

Write \(g=g_a\), \(c=a+1\) and \(d_0=a^2+a+1\). Then \(\widetilde A=S/(g^2,g_x^2,g_y^2,g_z^2,h_a^2)\). We seek four degree-five cycles satisfying the presentation of \(P_a\) modulo boundaries. Define
\begin{align*}
 U&=c(x^5+x^2y^3)+yz^4+y^4z,\\
 V&=cy^5+x^3y^2+x^2yz^2+xy^3z,\\
 Z&=x^4y+xy^4,\\
 T&=cz^5+(a^2+1)x^2y^2z+axyz^3+a^2xy^4.
\end{align*}
For each of these quintics \(F\), evaluating \(\Phi_a(mgF)\) on the degree-four monomials \(m\) gives zero by the defining formula for \(\Phi_a\). The perfect pairing of \(\widetilde A\) proves the cycle assertions. The four linear relations hold modulo boundaries by the polynomial identities
\begin{align*}
 xU+yV+zZ&=xyg+cg_z^2,\\
 yU+zV+cxZ+xT&=(ay^2+cxz)g+cg_x^2,\\
 zU+xV+d_0yZ+yT&=(cx^2+ayz)g+cg_y^2,\\
 a^2xU+aczZ+zT&=acxyg+a^2cg_z^2+ch_a^2.
\end{align*}
The quadratic relations follow from
\begin{align*}
 a(xyU+x^2Z)&=(axy^2+g_x)g+xg_x^2+zg_y^2+a^2yg_z^2+yh_a^2,\\
 a(xyV+y^2Z)&=g_yg+zg_x^2+yg_y^2+xh_a^2,\\
 axyZ&=g_zg+yg_x^2+xg_y^2+zg_z^2,\\
 a(xyT+y^2U+x^2V)&=(ax^3+a^2y^3+d_0xyz+z^3)g\\
 &\qquad+d_0yg_x^2+cxg_y^2+azg_z^2+zh_a^2.
\end{align*}
These are equalities of polynomials; in \(\widetilde A\) their right sides are boundaries. Thus the classes define a map \(P_a\sh5\to \mathsf H(\widetilde A,g)\). Its pulled-back pairing, with shift removed, is a balanced degree-three form on \(P_a\). The nonzero value
\[
 \Phi_a(xyzT^2)=(1+a^2)^2+(1+a^4)+a^2=a^2
\]
shows that the pulled-back pairing is nondegenerate. Hence the map is injective and, by dimension, an isomorphism.
\end{proof}

\subsection{The odd-block formula}
We now use Theorem~\ref{thm:transition} to compute the total odd multiplicity.
\begin{theorem}\label{prop:odd}
Let \(m\) be the coefficient degree of \(a\), and let \(c_m\) be as in \eqref{eq:c}. For the number of odd Jordan blocks of multiplication by \(g_a\) on \(B_q\), we have
\[
 O_2(g_a)=8,\qquad O_{2^{n+1}}(g_a)=2^{n+2}(3+c_m(n))\quad(n\ge1).
\]
\end{theorem}
\begin{proof}
Put \(\cO_n(a)=\cO(g_a;B_{2^{n+1}})\). Since \(g_a^2=0\) on \(B_4\), Proposition~\ref{prop:seed} gives \(\cO_1(a)=P_a\sh3\). The coordinate-square identity of Section 3 and Lemma~\ref{lem:primitive} give
\[
 \cO_{n+1}(a)\simeq \mathsf H(\cF(\cO_n(a^2)),g_a).
\]
We claim that there are nonnegative integers \(U_n,V_n\) and integer shifts \(r_i,s_j\) such that
\[
 \cO_n(a)\simeq
 \bigoplus_{i=1}^{U_n}P_{a^{2^{n-1}}}\sh{r_i}
 \oplus\bigoplus_{j=1}^{2V_n}A_a\sh{s_j},
 \qquad V_n>0\Longrightarrow a^{2^n}=a.
\]
We prove this assertion by induction using Theorem~\ref{thm:transition}. The assertion is clear for \(n=1\). Suppose it holds at level \(n\). In \(\cO_n(a^2)\) each copy of \(P_{a^{2^n}}\) gives two copies of the same module except when \(a^{2^{n+1}}=a\), in which case it gives one such copy and two copies of \(A_a\). Every apolar pair in the input consists of copies of \(A_{a^2}\) and gives two copies of \(P_a\). Its occurrence implies \((a^2)^{2^n}=a^2\), hence \(a^{2^n}=a\), so that \(P_a=P_{a^{2^n}}\). This completes the induction. For finite \(m\), the equality \(a^{2^n}=a\) holds precisely when \(m\mid n\); for \(m=\infty\) it never holds.

Consequently the multiplicities satisfy \((U_1,V_1)=(1,0)\) and
\[
 (U_{n+1},V_{n+1})=\begin{cases}
 (U_n+2V_n,U_n),&m\mid n+1,\\
 (2U_n+2V_n,0),&m\nmid n+1,
 \end{cases}
\]
with the second rule always used if \(m=\infty\). Their sum doubles at each step, giving \(U_n+V_n=2^{n-1}\). If \(2\le m<\infty\), the resonant indices are not consecutive. At a resonant index \(n\), the preceding value \(V_{n-1}\) is zero, so \(V_n=U_{n-1}=2^{n-2}\). At the other indices \(V_n=0\). Thus \(V_n=2^{n-2}\mathbf1_{m\mid n}\). If \(m=1\), every transition is resonant and the recurrence becomes \(V_{n+1}=2^{n-1}-V_n\), with \(V_1=0\). Substitution, or induction, gives \(V_n=(2^{n-1}+(-1)^n)/3\). Finally, when \(m=\infty\), no transition is resonant and \(V_n=0\) for all \(n\). In each case, we obtain
\[
 O_{2^{n+1}}(g_a)=\dim_k\cO_n(a)=24U_n+40V_n=2^{n+2}(3+c_m(n)).
\]
Finally, \(g_a=0\) in \(B_2\), whence \(O_2(g_a)=\dim_k B_2=8\).
\end{proof}

\section{The \texorpdfstring{\(F\)}{F}-signature spectra of quartic suspensions}
\subsection{Theorems A and B}
\begin{proof}[Proof of Theorem B]
\textup{i)} For nonzero polynomials \(f_1,\ldots,f_t\) with zero constant terms in disjoint variable sets over a perfect field of characteristic two, the total odd multiplicities satisfy
\[
 O_{2^e}\Big(\sum_i f_i\Big)=\prod_i O_{2^e}(f_i)\qquad(e\ge1).
\]
Indeed, for \(f\) in \(N\) variables, put \(K_e(f)=\ell(Y_f/\m^{[2^e]})\) and define
\[
 G_f(w)=(1-2^{N+1}w)\sum_{h\ge0}K_h(f)w^h.
\]
Here \(N\) is the number of variables of the particular polynomial \(f\). The finite-level identity in the proof of Proposition~\ref{prop:profile} and \eqref{eq:diff} give
\[
 G_f(w)=1+\sum_{e\ge1}O_{2^e}(f)w^e.
\]
Monsky's Hadamard-product identity \cite[Theorem 1.6]{Monsky09} (see also \cite[Theorem 3.1]{ASS}) identifies \(G_{\sum_i f_i}\) with \(G_{f_1}\odot\cdots\odot G_{f_t}\), where \(\odot\) denotes the coefficientwise product. Comparing coefficients gives the displayed equality.

Applying it to the quartics and using Theorem~\ref{prop:odd}, we obtain
\[
 O_2\Big(\sum_i g_{a_i}\Big)=8^t,\qquad
 O_{2^{n+1}}\Big(\sum_i g_{a_i}\Big)=2^{t(n+2)}\prod_i(3+c_{m_i}(n)).
\]
Taking \(N=3t\) in \eqref{eq:diff}, we obtain \(\sigma_2=1/2\), and summing the subsequent differences gives the formula in Theorem~B(i). Since \(0\le c_m(n)\le1\), the series converges uniformly in all degrees. In particular,
\begin{equation}\label{eq:signature}
 S_t(\mathbf m)=\frac12-\frac1{2^{t+1}}\sum_{n\ge1}\frac{\prod_i(3+c_{m_i}(n))}{2^{(2t+1)n}}.
\end{equation}

\textup{ii)} Fix all degrees except the \(j\)th, and put
\[
 W_n=2^{-(2t+1)n}\prod_{i\ne j}(3+c_{m_i}(n)).
\]
Then \(0<W_{n+1}\le(4/3)^{t-1}2^{-(2t+1)}W_n<W_n\). Suppose first that \(2\le m<m'\le\infty\). The variable contribution to the finite sum is \(\sum_{hm\le e-1}W_{hm}\); the sum for \(m'\) has no more terms, and each corresponding term is smaller (the sum is empty for \(m'=\infty\)). This proves nondecrease of the normalized splitting numbers and strict increase of the signatures in this range. It remains to compare degrees one and two. The difference \(c_1(n)-c_2(n)\) vanishes at \(n=1,2\), is at least \(1/2\) at odd \(n\ge3\), and lies in \((-1/3,0)\) at even \(n\ge4\). Pair each odd index with the following even index. Each complete pair has positive weighted sum, since the weights decrease, and an unpaired final odd index also contributes positively. Thus every finite partial sum has the required ordering and the infinite sum is strictly ordered. Comparison via degree two covers all larger degrees.

To prove rationality, let \(k\) be the number of degrees equal to one, let \(I\) be the set of finite-degree positions other than these, and set \(L_J=\lcm(m_i:i\in J)\) for \(J\subseteq I\), with \(L_\varnothing=1\). Put \(z=2^{-(2t+1)}\). Expanding the product in \eqref{eq:signature} and summing geometric series gives
\[
 S_t(\mathbf m)=\frac12-\frac1{2^{t+1}}\sum_{J\subseteq I}\sum_{h=0}^k
 3^{t-k-|J|}\binom{k}{h}(11/3)^{k-h}(4/3)^h
 \frac{(z(-1/2)^h)^{L_J}}{1-(z(-1/2)^h)^{L_J}}.
\]
In particular the signature is rational. For \(t=2\) and finite \(m_1,m_2\ge2\), the formula reads
\[
 S_2(m_1,m_2)=\frac{115}{248}-\frac3{8(32^{m_1}-1)}-\frac3{8(32^{m_2}-1)}
 -\frac1{8(32^{\lcm(m_1,m_2)}-1)}.
\]
The resulting formula for \(k=0\) is the numerical prediction of \cite[Theorem 3.2]{ASS}.

\textup{iii)} Suppose all degrees are at least two or infinite. Let \(B=2^{2t+1}\), and let \(r_{\mathbf m}(n)\) count the finite entries of \(\mathbf m\) dividing \(n\). Equation \eqref{eq:signature} gives a base-\(B\) expansion
\[
 2^{t+1}(1/2-S_t(\mathbf m))=\sum_{n\ge1}3^{t-r_{\mathbf m}(n)}4^{r_{\mathbf m}(n)}B^{-n}.
\]
The integer digits lie in \([3^t,4^t]\subset[0,B-2]\). If two expansions first differ at \(n_0\), the absolute difference of their tails is at most \((4^t-3^t)B^{-n_0}/(B-1)<B^{-n_0}\). Thus the sign of the difference is the sign of the first different digit. Write \(\nu_{\mathbf m}(d)\) for the multiplicity of a finite degree \(d\). Since \(r_{\mathbf m}(n)=\sum_{d\mid n}\nu_{\mathbf m}(d)\), the first different divisibility count occurs at the smallest degree at which the multiplicities differ. For nondecreasing tuples, if \(\mathbf m<_{\rm lex}\mathbf n\), the multiplicity of that degree in \(\mathbf m\) is larger. Its first different digit is therefore larger and its signature is smaller. It follows that the map is strictly order-preserving. Equality of signatures forces equality of all digits and hence of all divisibility counts. Möbius inversion gives
\[
 \nu_{\mathbf m}(d)=\sum_{c\mid d}\mu(d/c)r_{\mathbf m}(c).
\]
Here \(\mu\) is the number-theoretic Möbius function. The remaining \(t-\sum_{d\ge2}\nu_{\mathbf m}(d)\) entries are infinite.
\end{proof}

\begin{proof}[Proof of Theorem A]
For \(t=1\), the series inside the factor \(1/4\) is \(\sum_{n\ge1}(3+c_m(n))/8^n\). Its values are \(11/21-4/51\) for \(m=1\), \(3/7+1/(8^m-1)\) for finite \(m\ge2\), and \(3/7\) for \(m=\infty\). Substitution in \eqref{eq:signature} gives the asserted values of \(s(X_a)\), and \eqref{eq:integral} gives the Hilbert--Kunz multiplicities. The strict monotonicity follows from Theorem B(ii), and the limit is \(11/28\). Positivity follows from Proposition~\ref{prop:profile}, and the four-dimensional suspensions have isolated singularities by the smoothness calculation in Proposition~\ref{prop:seed}.
\end{proof}

\subsection{Derived sets of the spectra}
\begin{proof}[Proof of Theorem C]
\textup{i)} Give \(\N_{>0}\cup\{\infty\}\) the one-point compactification topology: the finite points are isolated and finite degrees tend to \(\infty\) in the usual sense. For each fixed \(n\), the function \(m\mapsto c_m(n)\) is continuous because it vanishes at finite \(m>n\). Uniform convergence in \eqref{eq:signature} gives continuity of \(S_t\) on the product. Let \(K_j\) be the compact subset of tuples with at least \(j\) infinite entries. Since the finite tuples are dense in \(K_0\), continuity gives \(S_t(K_0)\subseteq\overline{\mathcal Q_t}\). Conversely, \(S_t(K_0)\) is compact and contains \(\mathcal Q_t\), giving the reverse inclusion.

Let a sequence of distinct values in \(S_t(K_j)\) converge. By compactness, a sequence of corresponding preimages has a subsequence converging to a tuple in \(K_j\). Passing further to a subsequence fixes a set of \(j\) infinite coordinates. If the limiting tuple had exactly those infinite entries, all other coordinates would eventually be constant, contrary to distinctness of the values. Thus the limit belongs to \(S_t(K_{j+1})\). Conversely, for a tuple in \(K_{j+1}\), replace one infinite entry by finite degrees tending to infinity. The resulting tuples belong to \(K_j\), and Theorem B(ii) makes their signatures strictly increasing toward the prescribed value. We have proved \((S_t(K_j))'=S_t(K_{j+1})\) for \(0\le j<t\). Since a subset of \(\mathbb R\) and its closure have the same derived set, the asserted formula follows by induction. The argument uses strict coordinatewise monotonicity, not injectivity of \(S_t\) on tuples that may have entries equal to one. Evaluating \eqref{eq:signature} at the all-infinite tuple gives the stated singleton, whose derived set is empty.

\textup{ii)} Theorem B(iii) identifies the restricted spectrum with nondecreasing finite integer tuples of length \(t\) under lexicographic order. For \(t=1\) the type is \(\omega\); inductively, each fixed first entry gives a block of type \(\omega^{t-1}\). The ordinal sum of these blocks is \(\omega^{t-1}\cdot\omega=\omega^t\).
\end{proof}

The signatures in these families are positive by Proposition~\ref{prop:profile}; hence the rings are strongly \(F\)-regular by \cite{AL,Tucker}. The rings are multiplicity-two hypersurfaces of dimension \(3t+1\). For \(t\ge2\), their singular locus contains the positive-dimensional subspace given by \(u=v=x_i=y_i=0\) for all \(i\) and \(\sum_i z_i=0\): the partial derivatives vanish there, and \(\sum_i z_i^4=(\sum_i z_i)^4=0\). Thus these sums, unlike a single quartic, need not be isolated singularities; in fact none is isolated for \(t\ge2\). Adjoining formal variables preserves the signature by \eqref{eq:moment}. Consequently, in each dimension at least \(3t+1\) the \(t\)th derived set of the full strongly \(F\)-regular hypersurface signature spectrum over an algebraically closed field of characteristic two contains the positive number \(S_t(\infty,\ldots,\infty)\). This does not identify the restricted spectrum with the full spectrum.

Even equality of all splitting numbers does not determine the colength profile, as the following example shows.
\begin{remark}\label{rem:cross}
Equality of all splitting numbers need not imply equality of the principal-pair signature functions. Let \(a,b\in\F_8\) be roots of \(T^3+T+1\) and \(T^3+T^2+1\), respectively. By Theorem B(i), the splitting numbers of \(X_a\) and \(X_b\) are equal. At \(q=16\), row reduction of the graded blocks of multiplication by \(g_a^j\) and \(g_b^j\) gives the following colengths:
\[
\begin{array}{c|rrr}
j&1&2&3\\\hline
E_{16}(j;a)&772&1504&2172\\
E_{16}(j;b)&764&1504&2180
\end{array}
\]
The supplementary script computes these colengths as degrees of zero-dimensional homogeneous quotients over the two presentations of $\F_8$. The differences are $8,0,-8$, so Proposition~\ref{prop:profile} shows that the two principal-pair signature functions cross.
\end{remark}

\section{Binary forms and the ascending chain condition}
We use splitting types of rank-two bundles on $\mathbb P^1$ to construct increasing sequences of signatures of three-dimensional suspensions in every characteristic.

Throughout this section let \(f\in K[x,y]\) be a nonzero homogeneous polynomial of degree \(D>0\) over a perfect field of characteristic \(p\), and let \(D_f\) be its effective zero divisor on \(\mathbb P^1_K\). Use the notation \(B_q,E_q(j),H_f\) and \(Y_f\) from Section 2 with \(N=2\).
\subsection{Splitting types and finite-field configurations}
For syzygy gaps in two-variable Hilbert--Kunz theory, see \cite{MT,Teixeira}. We describe the syzygies of $x^q,y^q,f^j$ via the following rank-two bundle.
\begin{proposition}\label{prop:binary} With the notation above, the following statements hold.
\begin{enumerate}
\item[i)] For \(j\ge1\), define the rank-two bundle \(V_{q,j}\) on \(\mathbb P^1\) by
\[
 0\to V_{q,j}\to\cO_{\mathbb P^1}^{\oplus2}\xrightarrow{(x^q,y^q)}\cO_{jD_f}(q)\to0.
\]
Write \(V_{q,j}\simeq\cO(-u)\oplus\cO(-v)\), with \(u\le v\). Then \(u,v\ge0\), \(u+v=Dj\), and \(F^*V_{q,j}\simeq V_{pq,pj}\) for absolute Frobenius \(F\). Moreover,
\begin{equation}\label{eq:binaryrank}
 E_q(j)=qDj-uv=qDj-\frac{(Dj)^2}{4}+\frac{(v-u)^2}{4},\qquad
 \rank(f^j\mid B_q)=(q-u)(q-v).
\end{equation}
\item[ii)] If \(D_f\) is reduced, \(D\ge3\), and \(q\ge D\), then \(E_q(1)\le Dq-D+1\), with equality precisely when the configuration is projectively equivalent, over an algebraic closure, to a subset of \(\mathbb P^1(\F_q)\).
\end{enumerate}
\end{proposition}
\begin{proof}
\textup{i)} Since \(x^q,y^q\) have no common projective zero, the displayed map of sheaves is surjective. Its kernel is locally free of degree \(-Dj\). Flatness of Frobenius on the projective line \cite{Kunz} gives the pullback identity. The Birkhoff--Grothendieck theorem \cite{Groth} and the inclusion into \(\cO^{\oplus2}\) give the assertions on \(u,v\). Projection onto the first two components identifies syzygies of \((x^q,y^q,f^j)\) with pairs \((A,B)\) such that \(f^j\mid Ax^q+By^q\). The generator degrees are thus \(q+u,q+v\). Writing \(S_0=K[x,y]\), we obtain the graded free resolution
\[
\begin{aligned}
 0\longrightarrow S_0(-q-u)\oplus S_0(-q-v)
 &\longrightarrow S_0(-q)^2\oplus S_0(-Dj)\\
 &\longrightarrow S_0\longrightarrow S_0/(x^q,y^q,f^j)\longrightarrow0.
\end{aligned}
\]
It need not be minimal, but it gives the Hilbert numerator
\[
 1-2z^q-z^{Dj}+z^{q+u}+z^{q+v},
\]
half the second derivative at one gives the colength in \eqref{eq:binaryrank}; subtracting it from \(q^2\) gives the rank.

\textup{ii)} Suppose that \(D_f\) is reduced with at least three points. No nonzero constant pair can satisfy the defining condition on all its distinct Frobenius images, so \(u\ge1\) for \(j=1\). A nonzero section of \(V_{q,1}(1)\) is a pair of linear forms \((A,B)\), which must be independent: otherwise their common linear factor vanishes at at most one point, and all remaining points would have the same Frobenius image. The projectivity \([x:y]\mapsto[-B:A]\) agrees with \([x:y]\mapsto[x^q:y^q]\) on the configuration. Normalize three points to \(0,1,\infty\) by a projectivity \(C\). Composing the original projectivity with \(C^{-1}\) on the source and the coefficientwise \(q\)th power of \(C\) on the target gives a projectivity fixing \(0,1,\infty\), hence the identity. It follows that all normalized coordinates lie in \(\F_q\). Conversely, such a configuration gives the desired pair of linear forms by reversing the normalization. Thus \(u=1\) precisely in this case. Since \(u+v=D\) and \(u\ge1\), one has \(uv\ge D-1\), with equality exactly when \(u=1\). This proves the assertion.
\end{proof}
For a reduced configuration of at least three points over \(\overline{\F}_p\), normalize three of its points to \(0,1,\infty\). Define \(m(D_f)\) to be the degree over \(\F_p\) of the field generated by the remaining normalized coordinates. A different ordering gives rational cross-ratio transformations over the prime field, with rational inverse, so the generated field does not change. Proposition~\ref{prop:binary} implies that the equality \(E_q(1)=Dq-D+1\) for \(q=p^e\ge D\) occurs precisely when \(m(D_f)\mid e\). In particular the tail of the first-colength sequence determines the configuration degree.

For forms of even degree, the splitting-type gap determines the deviation from the maximal rank.
\begin{proposition}\label{prop:gap}
Suppose \(D=2r\). Write \(x_+=\max(x,0)\) for real \(x\). Then the following statements hold.
\begin{enumerate}
\item[i)] One has
\[
 \rank(f^j\mid B_q)\le(q-rj)_+^2,
\]
with equality for \(f=x^ry^r\). If \(rj<q\), let \(k_{q,j}\) be the nullity of the central graded multiplication map
\[
 f^j:(B_q)_{q-1-rj}\to(B_q)_{q-1+rj}.
\]
Then \(k_{q,j}=(v-u)/2\), and
\begin{equation}\label{eq:central}
 \rank(f^j\mid B_q)=(q-rj)^2-k_{q,j}^2.
\end{equation}
\item[ii)] For \(0<j/q\le1/r\), put \(\delta_f(j/q)=(v-u)/q\). This extends to a nonnegative \(2r\)-Lipschitz function on \([0,1/r]\), vanishing at both endpoints, and
\begin{equation}\label{eq:deficit}
 \frac2{3r}-s(Y_f)=\frac12\int_0^{1/r}\delta_f(t)^2\,dt.
\end{equation}
\item[iii)] If \(r=2\), the splitting numbers satisfy
\begin{equation}\label{eq:quarticbinary}
 a_q(Y_f)=\frac{q^3+2q}{3}-2\sum_{1\le j<q/2}k_{q,j}^2.
\end{equation}
\end{enumerate}
\end{proposition}
\begin{proof}
\textup{i)} If \(rj\ge q\), the power has degree above the socle degree of \(B_q\) and vanishes. Otherwise \eqref{eq:binaryrank} and \(u+v=2rj\) give the rank bound. Monomial counting gives equality for \(x^ry^r\). A kernel element of the central map is a polynomial \(C\) of degree \(q-1-rj\) satisfying \(f^jC=Ax^q+By^q\) with \(A,B\) of degree \(rj-1\). Since the total degree is less than \(2q\), there is no nonzero relation between \(x^q\) and \(y^q\) in that degree, and the pair is unique. Conversely any pair of these degrees in the kernel of the defining map of \(V_{q,j}\) gives such a polynomial. Hence the kernel identifies with \(H^0(V_{q,j}(rj-1))\), of dimension \(rj-u=(v-u)/2\), proving \eqref{eq:central}.

\textup{ii)} The Frobenius pullback identity in Proposition~\ref{prop:binary}(i) multiplies both splitting degrees by \(p\). Hence \((v-u)/q\) is unchanged when \(j/q\) is replaced by \(pj/(pq)\). At grid nodes \(t=j/q\), \eqref{eq:binaryrank} gives \(\delta_f(t)^2/4=H_f(t)-1+(1-rt)^2\). The right-hand side is continuous and nonnegative on the dense set of grid points. Its values at the two endpoints are zero, since \(H_f(0)=0\) and \(H_f=1\) on \([1/r,1]\) by degree and continuity. Twice its nonnegative square root is the required continuous extension. The inclusions
\[
 V_{q,j}(-D_f)\subseteq V_{q,j+1}\subseteq V_{q,j}
\]
with \(V_{q,0}=\cO_{\mathbb P^1}^{\oplus2}\), show that the least twist admitting a nonzero section increases by at most \(2r\). Thus \(0\le u_{j+1}-u_j\le2r\). Since the gap is \(2rj-2u_j\), adjacent normalized gaps differ by at most \(2r/q\). Any two nodes with denominators that are powers of \(p\) can be expressed on a common Frobenius grid. Summing the adjacent-node estimates on that grid gives the Lipschitz bound between the two nodes. Continuity and density extend it to the whole interval, including the endpoints. Integrating the gap identity using \eqref{eq:integral} proves \eqref{eq:deficit}.

\textup{iii)} Equation \eqref{eq:moment} implies \(a_q(Y_f)=q^2+2\sum_{j\ge1}\rank(f^j\mid B_q)\), because a Jordan block of length \(l\) contributes \(l+2\sum_{j\ge1}(l-j)_+=l^2\). Substituting \(r=2\) in \eqref{eq:central} and summing the squares gives \eqref{eq:quarticbinary}.
\end{proof}

\subsection{The dimension threshold for ACC}
\begin{theorem}\label{thm:binary}
Let \(r\ge2\). Then the following statements hold.
\begin{enumerate}
\item[i)] If \(D_f\) is a reduced divisor of degree \(2r\) and is projectively equivalent to a subset of \(\mathbb P^1(\F_q)\), where \(q\ge2r\), then
\[
 \frac2{3r}-s(Y_f)\ge\frac{4(r-1)^3}{3rq^3}.
\]
\item[ii)] Let \(f_T\) be a family of homogeneous binary forms of degree \(2r\) over a finite field \(k_0\), of parameter degree at most \(b\ge1\), whose geometric generic ranks attain the bound in Proposition~\ref{prop:gap}. For an algebraic parameter of degree \(m=[k_0(a):k_0]>b/(4r)\), with \(f_a\ne0\), one has
\[
 0\le\frac2{3r}-s(Y_{f_a})\le\frac{bp^2}{16m}.
\]
\item[iii)] The signatures of suspensions of squarefree binary forms of degree \(2r\) over \(\overline{\F}_p\) have supremum \(2/(3r)\), which is not attained, and contain a strictly increasing sequence tending to it.
\end{enumerate}
\end{theorem}
\begin{proof}
\textup{i)} The upper bound on the signature follows from \eqref{eq:deficit}. Every reduced configuration over \(\overline{\F}_p\) is defined over a finite field. Under the hypothesis of (i), Proposition~\ref{prop:binary}(ii) gives \((u,v)=(1,2r-1)\) for \(j=1\). Thus \(\delta_f(1/q)=2(r-1)/q\). Put \(h=2(r-1)/q\). The Lipschitz bound gives
\[
 \delta_f(t)\ge T(t):=\max\{0,h-2r|t-1/q|\}.
\]
Since \(q\ge2r\), the support of \(T\) lies in \([0,1/r]\). Thus \eqref{eq:deficit} gives
\[
 \frac2{3r}-s(Y_f)\ge\frac12\int_0^{1/r}T(t)^2\,dt
 =\int_0^{h/(2r)}(h-2rx)^2\,dx
 =\frac{h^3}{6r}=\frac{4(r-1)^3}{3rq^3},
\]
which proves the asserted lower bound and, in particular, strictness for reduced configurations over \(\overline{\F}_p\).

\textup{ii)} Choose the largest \(p\)-power \(Q\) with \(bQ^2/(4r)<m\). For \(1\le j<Q/r\) the determinant of the central block is a nonzero polynomial in \(T\) of degree at most \(bj(Q-rj)\le bQ^2/(4r)\). It cannot vanish at \(a\), so the ranks at level \(Q\) agree with the generic ranks. Write \(Q=rL+\rho\), \(0\le\rho<r\). By the moment formula, the generic splitting number is
\[
 a_Q(Y_{f_\eta})=Q^2+2\sum_{j=1}^{L}(Q-rj)^2.
\]
Using \(\sum_{j=1}^Lj=L(L+1)/2\) and \(\sum_{j=1}^Lj^2=L(L+1)(2L+1)/6\), we obtain
\[
 \sigma_Q(\eta)=\frac2{3r}+\frac{r}{3Q^2}+\frac{\rho(r-\rho)(2\rho-r)}{3rQ^3}.
\]
If \(Q\ge r\), the inequalities \(\rho(r-\rho)\le r^2/4\) and \(|2\rho-r|\le r\) show that the last term is at least \(-r^2/(12Q^3)\), so \(\sigma_Q(\eta)-2/(3r)\ge r/(4Q^2)\). On the other hand \eqref{eq:error} gives \(\sigma_Q(a)-s(Y_{f_a})\le r/(2Q^2)\). Since \(\sigma_Q(a)=\sigma_Q(\eta)\) and \(Q\) is maximal, we obtain
\[
 \frac2{3r}-s(Y_{f_a})\le\frac{r}{4Q^2}\le\frac{bp^2}{16m}.
\]
If \(Q<r\), then \(m\le bp^2Q^2/(4r)<bp^2r/4\), and the universal bound \(s(Y_{f_a})\ge1/(2r)\) from Proposition~\ref{prop:profile} gives the desired inequality in this case as well.

\textup{iii)} To approach the upper bound, choose a finite field \(k_0\) with at least \(r\) elements and pairwise distinct \(a_1,\ldots,a_r\) and pairwise distinct \(b_1,\ldots,b_r\) in it. Put
\[
 f_T=\prod_{i=1}^r(x-a_iTy)(y-b_iTx).
\]
At \(T=0\) the form is \(x^ry^r\), so the generic ranks attain the upper bound in Proposition~\ref{prop:gap}. For all but finitely many nonzero parameters the form is squarefree: distinctness within each group is automatic, while a coincidence between the groups requires \(a_ib_jT^2=1\). Every such algebraic parameter has strictly smaller signature by (i), and (ii) gives convergence to the upper bound as the parameter degrees tend to infinity. Thus the signatures approach the upper bound from below; a strictly increasing subsequence exists by Theorem~\ref{thm:spec}. By Proposition~\ref{prop:profile}, the signatures are positive, so the examples are strongly \(F\)-regular \cite{AL,Tucker}; squarefreeness implies isolated singularities by the Jacobian criterion, and the term \(uv\) gives multiplicity two.
\end{proof}
\begin{proof}[Proof of Theorem D]
\textup{i)} By Theorem~\ref{thm:binary}(iii), ACC does not hold in dimension three in any prime characteristic, since the ranks and signatures are unchanged under extension of perfect coefficient fields. By the splitting-rank formula \eqref{eq:moment}, adjoining formal variables preserves the signatures, so ACC cannot hold in dimensions at least three. In dimensions zero and one a strongly \(F\)-regular local ring is regular. In dimension two, by \cite[Part I]{LMM}, a complete strongly \(F\)-regular local \(k\)-algebra with residue field \(k\) is of the form \(k[[x,y]]^G\) for a finite linearly reductive group scheme acting freely off the origin, including the trivial group. Its signature is \(1/|G|\) by \cite[Part I]{LMM}, where \(|G|\) is the scheme-theoretic order. In particular this formula applies also to non-\'{e}tale linearly reductive group schemes. The reciprocals of positive integers satisfy ACC. For the more general transformation rule for the $F$-signature under finite local extensions and its applications to finite torsors over strongly $F$-regular singularities, see \cite[Theorem B and Theorem 4.8]{CR22}.

\textup{ii)} This is Theorem~\ref{thm:binary}(iii) and the final assertion of its proof.
\end{proof}
The distinct first accumulation points \(2/(3r)\), \(r\ge2\), tend to zero. Hence zero belongs to the second derived set of the three-dimensional strongly \(F\)-regular hypersurface signature spectrum in every prime characteristic.

In contrast, the following corollary gives ACC for forms with at most three distinct projective roots.
\begin{corollary}\label{cor:three}
Over a fixed algebraically closed field of characteristic \(p\), the signatures of suspensions of nonzero homogeneous binary forms of positive degree with at most three distinct projective roots satisfy ACC.
\end{corollary}
\begin{proof}
For a form of degree \(D\), powers with \(Dj>2(q-1)\) vanish in \(B_q\), so \eqref{eq:integral} gives \(s(Y_f)\le4/D\). Proposition~\ref{prop:profile} gives positivity. Thus every increasing chain starting at \(\epsilon>0\) uses degrees at most \(4/\epsilon\). After a projective change of coordinates, the roots of any such form belong to \(\{0,1,\infty\}\), and a change of scale in \(v\) absorbs the nonzero scalar. Since the degree is bounded, there are only finitely many multiplicity patterns, and hence only finitely many signatures in the chain.
\end{proof}

\subsection{Four projective points and nonmonotonicity in the degree}
For the family \(f_a=xy(x-y)(x-ay)\), put \(R_a=Y_{f_a}\). The normalized configuration is \(\{0,1,\infty,a\}\).
The estimates of Theorem~\ref{thm:binary} take a more explicit form in this case.
\begin{corollary}\label{cor:four}
Let \(a\in\overline{\F}_p\setminus\{0,1\}\) have degree \(m\) over \(\F_p\). Then the following statements hold.
\begin{enumerate}
\item[i)] For \(q\ge3\),
\[
 E_q(1)=4q-4+\mathbf1_{a^q=a}.
\]
For the additional specializations \(a=0\) and \(a=\eta\), where \(\eta\) is transcendental over \(\F_p\) and is taken in a perfect extension field, \(a_q(R_a)=(q^3+2q)/3\) and \(s(R_a)=1/3\).
\item[ii)] One has
\[
 \frac{2}{3p^{3m}}\le\frac13-s(R_a)\le\min\left\{\frac1{27},\frac{p^2}{24m}\right\}.
\]
In particular a strictly increasing sequence tending to \(1/3\) exists within this family.
\end{enumerate}
\end{corollary}
\begin{proof}
\textup{i)} For \(q\ge4\) the first formula follows from Proposition~\ref{prop:binary}(ii), since the least splitting degree for \(j=1\) is either one or two. For \(q=3\), multiplication by \(f_a\) has rank one if \(a+1\ne0\) and rank zero otherwise, by its coefficient of \(x^2y^2\). This gives the same formula.

At \(a=0\), \(f_0=x^2y(x-y)\). For \(0<2j<q\), two syzygies of degree \(q+2j\) for \(x^q,y^q,f_0^j\) follow from
\[
 x^{q-2j}f_0^j=x^qy^j(x-y)^j,
 \qquad y^{q-j}=Ax^{q-2j}+B(x-y)^j.
\]
The second identity is obtained by expanding \(y=x-(x-y)\) and separating terms divisible by \(x^{q-2j}\) or \((x-y)^j\); multiply it by \(x^{2j}y^j\) to obtain the syzygy. The two syzygies are linearly independent over the fraction field, since the second has nonzero \(y^q\)-coefficient and the first has none. The sum of generator degrees is \(2q+4j\) by Proposition~\ref{prop:binary}; if the smaller degree were less than \(q+2j\), all syzygies in that degree would be multiples of one generator. Hence both minimal degrees equal \(q+2j\). All the ranks at \(a=0\) attain the bound in Proposition~\ref{prop:gap}; the generic ranks therefore do as well. Equation \eqref{eq:quarticbinary} gives the splitting-number formula.

\textup{ii)} For the lower bound, choose \(q=p^m\). As \(a\notin\{0,1\}\), we have \(q\ge3\). The first-colength formula gives \(\delta_{f_a}(1/q)=2/q\). Integrating half the square of the tent of slope four below this gap gives \(2/(3q^3)\) by \eqref{eq:deficit}. For the upper bound, choose the largest \(p\)-power \(Q<\sqrt{8m}\). At each \(1\le j<Q/2\) the central determinant is a nonzero polynomial in the parameter of degree at most \(j(Q-2j)\le Q^2/8<m\). The level-\(Q\) ranks thus agree with the generic ranks. By \eqref{eq:error},
\[
 s(R_a)\ge\frac13+\frac2{3Q^2}-\frac1{Q^2}\ge\frac13-\frac{p^2}{24m}.
\]
Finally a leading monomial \(x^3y\) of \(f_a\) gives \(\rank(f_a^j\mid B_q)\ge(q-3j)_+(q-j)_+\) by leading-monomial counting. Integrating the corresponding profile bound gives \(s(R_a)\ge2\int_0^{1/3}(1-3t)(1-t)\,dt=8/27\). The upper bound on the deficit tends to zero as \(m\to\infty\), while the lower bound is positive. Since there exist parameters of arbitrarily large finite degree, a strictly increasing subsequence of signatures tends to \(1/3\). The supremum is not attained for algebraic parameters outside \(\{0,1\}\), whereas the transcendental parameter has signature \(1/3\).
\end{proof}

We finish by showing that the coefficient-degree monotonicity of Theorem B does not extend to the four-line family. From \eqref{eq:error}, for every \(q\),
\[
 \frac{a_q(R_a)-q}{q^3}\le s(R_a)\le\frac{a_q(R_a)}{q^3}.
\]
In the central map for \(f_a^j\), \(1\le j<q/2\), the matrix of size \(q-2j\) has entry at \((i,k)\), \(0\le i,k<q-2j\), equal to the coefficient of \(x^{2j+i-k}y^{2j-i+k}\) in \(f_a^j\). Coefficients outside the exponent range are zero.
\begin{proposition}\label{prop:counter}
In characteristic eleven, let \(a^2+5=0\) and \(b^4+3b^3+5b^2-5b-3=0\). Their degrees are two and four, respectively. Nevertheless, we have
\[
 s(R_a)\ge\frac{590476}{1771561}>\frac{443}{1331}\ge s(R_b).
\]
\end{proposition}
\begin{proof}
The polynomial \(T^2+5\) has no root in \(\F_{11}\). For \(P(T)=T^4+3T^3+5T^2-5T-3\), one has \(\gcd(P,T^{121}-T)=1\), so \(P\) has no factor of degree one or two and is irreducible. At \(q=11,j=2\) the central block has size seven. Its determinant factors over \(\F_{11}[T]\) as
\begin{multline*}
 (T^2-T+1)P(T)(T^4+4T^3-2T^2+4T+1)\\
 {}\cdot(T^4-2T^3+2T^2-T-4).
\end{multline*}
Thus \(k_{11,2}(b)\ge1\) and \(\delta_{f_b}(2/11)\ge2/11\). Integrating half the square of the tent of slope four in \eqref{eq:deficit} gives \(s(R_b)\le1/3-2/(3\cdot11^3)=443/1331\).

At \(q=121\) the central matrices specified above can be reduced over \(\F_{11}[T]/(T^2+5)\). The nullities are
\[
 \begin{array}{c|c}j&k_{121,j}(a)\\\hline 1,10&1\\ 2\le j\le60,\ j\ne10&0\end{array}
\]
For an explicit procedure, write \(f_a^j(x,1)=\sum_l c_{j,l}x^l\), with \(c_{0,0}=1\) and coefficients outside the support taken to be zero. The identity \(f_a(x,1)=x^3-(1+a)x^2+ax\) gives the recurrence
\[
 c_{j+1,l}=c_{j,l-3}-(1+a)c_{j,l-2}+ac_{j,l-1}.
\]
The central matrix has entries \(c_{j,2j+i-k}\), \(0\le i,k<121-2j\). Applying Gaussian elimination over \(\F_{11}[T]/(T^2+5)\) gives the displayed nullities, as also verified in the supplementary script. Therefore \eqref{eq:quarticbinary} yields \(a_{121}(R_a)=(121^3+2\cdot121)/3-4=590597\). The lower bound preceding the proposition now yields \(s(R_a)\ge(590597-121)/121^3\). The difference of the rational bounds is \(843/1771561>0\).
\end{proof}
Thus the extension degree of the cross-ratio does not determine the order of signatures in the four-line family, in contrast with the Brenner--Monsky quartics.

\end{document}